\documentclass[11pt]{article}
\usepackage[T1]{fontenc}
\usepackage{amsmath,amssymb,amsthm}
\usepackage[margin=1in]{geometry}
\newcommand{\D}{\mathbb D}
\newcommand{\B}{\mathbb B}
\newcommand{\T}{\mathbb T}
\newcommand{\Z}{\mathbb Z}
\newcommand{\N}{\mathbb N}
\newcommand{\C}{\mathbb C}
\newcommand{\R}{\mathbb R}
\newcommand{\Pp}{\mathbb P}
\newcommand{\DA}{\mathfrak D}
\newcommand{\wh}{\widehat}
\newcommand{\1}{\mathbf 1}
\DeclareMathOperator{\clos}{clos}
\DeclareMathOperator{\supp}{supp}
\DeclareMathOperator{\spn}{span}
\DeclareMathOperator{\Lin}{Lin}

\newenvironment{stmt}[1]{\par\medskip\noindent\textbf{#1}\ \itshape}{\upshape\par\medskip}
\newcommand{\pt}[1]{\par\medskip\noindent\textbf{#1}\ }

\title{Cyclic functions in polydiscs and balls via free polynomials and Fourier spectral smoothness}
\author{Evgeny Abakumov and Nikolai Nikolski}
\date{}

\begin{document}
\maketitle

The subject of this paper is the cyclicity phenomenon for the multi-shift operators on the Banach sequence (function) weighted spaces $X=\ell^p(\Z_+(\infty),w_\alpha)$ on the (additive) semigroup $\Z_+(\infty)$ consisting of all multiindices $\alpha=(\alpha_j)_{j\ge1}$, $\alpha_j\in\Z_+$ having a finite support $\supp(\alpha)=\{j\in\N:\alpha_j\ne0\}$. After the Fourier--Bohr transform $B$ (see below), the matter is on the holomorphic spaces $BX$ on certain Reinhardt domains in $\C^\infty$ or $\C^N$ (denoted below as $\D^\infty_{X'}$) where the mentioned cyclicity property of a function $F\in BX$ means
\[
BX=E_F=:\clos_{BX}\Big\{pF:\ p\ \text{polynomial in}\ \C^\infty\Big\}.
\]

In fact, we consider mostly the case when $F$ itself is a polynomial so that all happens on the finite variables sections $\D^N_{X'}$. The principal examples of the spaces considered $BX(\D^N_{X'})$ are \emph{the Hardy space} in the polydisc $H^2(\D^N)$ \emph{and its weighted analogs}, as well as \emph{the weighted Drury--Arveson spaces} $\DA^p_s$,
\[
BX=\DA^p_s=:B\ell^p(\Z_+(\infty),w_\alpha(s))
\]
on the unit $\ell^{p'}$-balls $\B^N_{p'}$, where
\[
w_\alpha(s)=\Big(\frac{\alpha!}{|\alpha|!}\Big)^{1/p'}(1+|\alpha|)^s
\]
(see details below). Obviously, for a function $F\in BX$, the condition
\begin{equation}\tag{NonV}
F(\zeta)\ne0,\ \forall\zeta\in\D^\infty_{X'}\ (\text{or }\forall\zeta\in\D^N_{X'})
\end{equation}
(NonV stands for \emph{nonvanishing}) is necessary for its cyclicity in $BX$.

The main idea of the paper is to look for possible restrictions on the Fourier spectrum of $F$ which, together with (NonV), guarantee the cyclicity. It is important to underline that our approach works for $\ell^p$ spaces with an arbitrary $p$, $1\le p\le\infty$, not only for $p=2$, and even for an arbitrary invariant Banach sequence lattice (ISL) $X$ (and thus for the corresponding holomorphic lattices on logarithmically convex Reinhardt domains).

Section 1 of the paper contains the main notation and definitions used in what follows.

In Section 2, we introduce and study the Wiener algebra $W(\Omega)$ of absolutely bounded power series over a Reinhardt domain $\Omega\subset\C^N$ and the related concept of ``free polynomials (functions)'' in $\Omega$. Rather surprisingly, the algebra $W(\Omega)$ appears to be nonseparable for the most convenient $\Omega$, excepting the polydiscs $\D^N$ (for which $W(\Omega)$ coincides with the classical Wiener algebra). This is why we mostly use the subalgebra $W_0(\Omega)$ generated by polynomials. Free polynomials are characterized in terms of the Fourier spectrum and the arguments of the coefficients. The dependence of this property on $\Omega$ is also considered.

Next, we show how one can use free polynomials (and functions) for the cyclicity problem: for any product $F$ of free polynomials (functions) in $\Omega$, the necessary condition (NonV) is also sufficient for the weak cyclicity of $F$ in $W(\Omega)$. This gives new norm cyclicity criteria for reflexive weighted Hardy-type spaces $BX$ containing $W_0(\Omega)$, $\Omega=\D^N$; the results concern functions with a rather small and distributed Fourier spectrum.

In Section 3, we consider the weighted Drury--Arveson-type spaces $\DA^p_s$ on the $\ell^{p'}$-balls of $\C^N$. Here, to the contrary, it is rather impossible to use the Wiener algebra $W(\B^N_{p'})$ for the whole space $\DA^p_s$. This is why we consider subspaces of $\DA^p_s$ with the Fourier spectra concentrated on a kind of diagonal in $\Z_+^N$. Namely, in Section 3, we define and study ``spectral subalgebras'' $\DA^p_s(S)$ of the Drury--Arveson spaces whose elements have enhanced boundary regularity and extend continuously to the closure of the unit ball $\B^N_{p'}$ (in fact, our approach develops an idea of S.~Richter and C.~Sundberg \cite{RiS2012}). In every such subalgebra $Y$, the necessary and sufficient condition of cyclicity is simply (NonV), $F(\zeta)\ne0$, $\zeta\in\D^N_{Y'}=\overline\B^N_{p'}$.

The known links of the above cyclicity problems to the Dilation Completeness Problem are briefly recalled in subsection 1.4 below, see also \cite{Nik2023}, \cite{HaS2025}, \cite{HaSh2025}.

\bigskip
\begin{center}\textbf{1. Introduction. General settings.}\end{center}

In principle, in this paper, the general setting and the notation system follow those of \cite{Nik2023}.

\pt{1.1. Invariant sequence lattices (ISL).} We consider sequence (function) spaces $X=X(\Z_+^N)$ on the integer grids $\Z_+^N$ calling an element $\alpha=(\alpha_1,\dots,\alpha_N)\in\Z_+^N$ a multiindex. When it is needed, we identify $\alpha$ with an infinite multiindex $(\alpha_1,\dots,\alpha_N,0,0,\dots)$. The infinite dimensional analogue $\Z_+(\infty)=:\bigcup_{N\ge1}\Z_+^N$ is also considered. \emph{Shortening the notation, we often write $\alpha\ge0$ in place of $\alpha\in\Z_+^N$} or $\alpha\in\Z_+(\infty)$. We write $\zeta^\alpha=\prod_j\zeta_j^{\alpha_j}$, $|\alpha|=\sum_j\alpha_j$, $\alpha!=\prod_j\alpha_j!$; $\Pp$ is the algebra of polynomials (in finitely many variables); for a power series $F=\sum_\alpha\wh F(\alpha)\zeta^\alpha$, $\sigma(F)=\{\alpha:\wh F(\alpha)\ne0\}$ is its \emph{Fourier spectrum}.

A vector space $X=X(\Z_+^N)$ is referred to as an \emph{Invariant Sequence Lattice} (\textbf{ISL}) if

1) $X$ is a Banach space of sequences (functions) $x=(x_\alpha)$ on $\Z_+^N$ (or $\Z_+(\infty)$) containing the unit vectors $\delta_\alpha$ (so that the polynomials are in $BX$),

2) if $x\in X$ and $y=(y_\alpha)$ such that $|y_\alpha|\le|x_\alpha|$, $\forall\alpha$, then $y\in X$ and $\|y\|\le\|x\|$,

3) the right shift operators act on $X$: $x=(x_\alpha)\in X\Rightarrow S^\beta x\in X$,
\[
S^\beta x=:(x_{\alpha-\beta})_\alpha,
\]
(where we mean $x_\gamma=0$ if one of the entries of $\gamma=(\gamma_1,\dots)$ is negative).

The standard examples of ISLs are $X=\ell^p(\Z_+^N)$ and the weighted spaces
\[
X=\ell^p(\Z_+^N,w_\alpha)=\Big\{(x_\alpha)_{\alpha\ge0}:\ (x_\alpha w_\alpha)\in\ell^p(\Z_+^N)\Big\},
\]
endowed with the norm $\|x\|=\|(x_\alpha w_\alpha)\|_{\ell^p}$ and subjected to the condition
\[
\sup_{\alpha\in\Z_+^N}\frac{w_{\alpha+\beta}}{w_\alpha}<\infty,\quad\forall\beta\in\Z_+^N .
\]
Similarly, one can define $X(w_\alpha)$ for every ISL $X$.

The dual lattice to $X$ is $X'$,
\[
X'=\Big\{\lambda=(\lambda_\alpha):\ \sum_{\alpha\ge0}\big|x_\alpha\lambda_\alpha\big|<\infty,\ \forall(x_\alpha)_{\alpha\ge0}\in X\Big\}.
\]
Always, $X'\subset X^*$, $X_*\subset X'$ (the dual and predual spaces, respectively), and $X'=X^*$ if $X$ is reflexive. For $X=\ell^p(w_\alpha)$ one has $X'=\ell^{p'}(1/w_\alpha)$.

Looking for shift invariant subspaces $E\subset X$ ($S^\beta E\subset E$, $\forall\beta\ge0$), the following complex domain version of the Fourier transform on $\Z_+^N$ (or $\Z_+(\infty)$) is useful (see also \cite{Boh1913}).

\pt{1.2. The Fourier--Bohr transform.} Let $X=X(\Z_+(\infty))$ be an ISL, $x\in X$, and $\zeta=(\zeta_1,\dots)\in\C^\infty$. If the series
\[
Bx(\zeta)=\sum_{\alpha\ge0}x_\alpha\zeta^\alpha
\]
converges absolutely \emph{it defines the Fourier--Bohr transform of $x$ at the point $\zeta$}. Here $\zeta^\alpha=\zeta_1^{\alpha_1}\cdots$ (a finite product since $\alpha\in\Z_+(\infty)$) stands for the standard multipower notation.

The common domain of the definition of all $Bx$, $x\in X$ is denoted $\D^\infty_{X'}$ or $\D^N_{X'}$,
\[
\D^\infty_{X'}=:\Big\{\lambda\in\C^\infty:\ (\lambda^\alpha)_{\alpha\ge0}\in X'\Big\},\qquad\D^N_{X'}=\D^\infty_{X'}\cap\C^N .
\]
$BX$ stands for the Banach space of the functions $Bx$, $x\in X$, with the norm of $X$ (for $X=\ell^p(\Z_+(N),w_\alpha)$ we write $BX=B\ell^p(\Z_+(N),w_\alpha)$; in particular, $W=B\ell^1(\Z_+(\infty))$ is the classical Wiener algebra). A function $F\in BX$ is called \emph{cyclic} in $BX$ if $E_F=BX$, where $E_F=\clos\{pF:p\in\Pp\}$ is the closure in the weak topology $\sigma(X,X')$ (the norm closure if $X'=X^*$ and so, for reflexive $X$). In particular, for $p=\infty$ the cyclicity is understood throughout in the weak-star topology $\sigma(\ell^\infty(w),\ell^1(1/w))$, not in the norm topology. Unless stated otherwise, closures of polynomially generated subspaces of an ISL below are taken in $\sigma(X,X')$.

For the ISL considered in this paper, these domains are identified as follows (see for example \cite{Nik2023}):

(1) \emph{for the weighted Hardy-type spaces $BX$}, $X=\ell^p(\Z_+^N,\alpha^s)$, where $s=(s_1,\dots,s_N)\in\R^N$ and $\alpha^s=:\prod_{j=1}^N(1+\alpha_j)^{s_j}$ ($\alpha\in\Z_+^N$)
\[
\D^N_{X'}=\D^N\quad\text{or}\quad\D^N_{X'}=\overline{\D}^N
\]
(for $1<p\le\infty$, according to $s_j\le1/p'$ for all $j$, or $s_j>1/p'$ for all $j$; in the remaining cases $\D^N_{X'}$ is the product of discs $\D$ and $\overline\D$; for $p=1$ the $j$th disc is closed if $s_j\ge0$ and open if $s_j<0$);

(2) \emph{for the Drury--Arveson spaces $\DA^p_s$},
\[
\D^N_{X'}=\B^N_{p'}=\Big\{\zeta\in\C^N:\ \Big(\sum_{j=1}^N|\zeta_j|^{p'}\Big)^{1/p'}<1\Big\},\quad\text{or}\quad\D^N_{X'}=\overline{\B}^N_{p'}
\]
(for $1<p\le\infty$, according to $sp'\le1$ or $sp'>1$; for $p=1$, the ball is open if $s<0$ and closed if $s\ge0$), where as usual $\frac1p+\frac1{p'}=1$, $1\le p\le\infty$.

\pt{1.3. Topology of the bounded pointwise convergence $\sigma_*(X)$} on a Banach function space $BX$ over a domain $\Omega$ is used many times in sections 2 and 3 below. By definition, $(\sigma_*)\lim_nF_n=F$ ($F_n,F\in BX$) means that $\sup_n\|F_n\|_X<\infty$ and $\lim_nF_n(\zeta)=F(\zeta)$ for every $\zeta$ in the (open) domain $\Omega$ of the definition.

For an ISL $BX=B\ell^p(\Z_+(\infty),w_\alpha)$, the matter is about the pointwise convergence on $\Omega=\D^\infty_{X'}$. (In the case $X\subset\ell^2(\Z_+(\infty))$ -- for which the Fourier series give a continuous embedding into $L^2(\T^\infty)$, isometric when $X=\ell^2$ -- one can instead consider almost everywhere convergence on $\T^\infty$). In the case of polynomials $F,F_n$ we are always on the finite dimensional sections of these domains.

\emph{In both cases, the $\sigma_*$-convergence entails the weak convergence $\sigma(X,X_*)$} (where $X_*$ is a predual of $X$ in which the finitely supported sequences are dense; for reflexive $X$ this is $X_*=X'$, and for $X=\ell^1$ it is $X_*=c_0$): indeed, $(\sigma_*)\lim_nF_n=F$ implies $\lim_n\wh F_n(\alpha)=\wh F(\alpha)$ for every $\alpha\in\Z_+(\infty)$ (the latter is obvious for $\Omega=\D^\infty_{X'}$ or $\Omega=\B^N_{p'}$ by the Cauchy formula on tori contained in $\Omega$, and for $\Omega=\T^\infty$ it follows from Egorov's theorem and the uniform $L^2$ bound), and a bounded sequence converging coordinatewise converges in $\sigma(X,X_*)$. (For $X=\ell^1$ the convergence in the topology $\sigma(\ell^1,\ell^\infty)$ would not follow: $\delta_n\to0$ coordinatewise but not weakly.)

\textbf{Conclusion:} \emph{If a vector subspace $L\subset X$ of an ISL $X$ is $\sigma_*$-dense in $X$, it is also dense in $\sigma(X,X_*)$, and in the case of a reflexive $X$, it is norm dense in $X$.}

\pt{1.4. Links to the Dilation Completeness Problem (DCP).} According to A.~Wintner \cite{Win1944}, A.~Beurling \cite{Beu1945}, and N.~Romanov \cite{Rom1946}, the following problem (to which we refer as the (periodic) DCP) is also closely related to several questions in the number theory Diophantine analysis:

\emph{to determine $2$-periodic odd functions $f$ on $\R$ such that $f\in L^2_{odd}(0,1)$ and $E_f=L^2(0,1)$ where}
\[
E_f=:\spn_{L^2(0,1)}\Big(D_nf:\ n=1,2,3,\dots\Big)=L^2_{odd}(0,1),\quad D_nf(x)=f(nx).
\]

Taking an orthonormal basis $e_n=\sqrt2\sin(\pi nx)$ in $L^2_{odd}(0,1)$ and using the Fourier series decompositions for $f=\sum_{n\ge1}\wh f(n)e_n$ we get the unitary equivalence of the dilations $D_n:L^2_{odd}(0,1)\to L^2_{odd}(0,1)$ and the dilations $D_n:\ell^2(\N)\to\ell^2(\N)$ defined by $D_n\delta_k=\delta_{nk}$, $\delta_k$ being the standard $0$--$1$ basis of $\ell^2(\N)$.

Also, the DCP is equivalent to the following completeness problem for \emph{the Hardy space $H=H^2_0(\D)$}: to describe $f\in H^2(\D)$, $f(0)=0$ such that
\[
H^2_0(\D)=\spn_{H^2}\Big(f(z^n):\ n\ge1\Big).
\]

In our language, \emph{the DCP is equivalent to the cyclicity problem in} the Hardy space $H^2(\D^\infty_2)=B\ell^2(\Z_+(\infty))$ over the Hilbert multidisc $\D^\infty_2$. To see that one can use the semigroup isomorphism $\N\leftrightarrow\Z_+(\infty)$ defined by the Euclid prime decomposition:
\[
n\longmapsto\alpha(n)\ (n\in\N),\quad\text{where }n=n(\alpha)=p^{\alpha(n)}:=\prod p_j^{\alpha_j},
\]
$p=(p_1,p_2,\dots)$ stands for the sequence of the consecutive primes ($p_1=2$, $p_2=3$, etc.) and $\alpha(n)=(\alpha_1,\alpha_2,\dots)$, $\alpha_j\in\Z_+$. This establishes a unitary mapping of $\ell^2(\N)$ onto $\ell^2(\Z_+(\infty))$, $(x_k)_{k\ge1}\mapsto(x_\alpha)_{\alpha\in\Z_+(\infty)}$, $\alpha=\alpha(k)$ which transforms the dilations $D_n$ on $\ell^2(\N)$ into the right shifts from point 1.1 above:
\[
S^{\alpha(n)}:\ell^2(\Z_+(\infty))\to\ell^2(\Z_+(\infty)),\quad\text{where }S^\alpha(x_\beta)=(x_{\beta-\alpha})_{\beta\in\Z_+(\infty)}.
\]
The next step in order to link the DCP with the cyclicity problem in $H^2(\D^\infty_2)$ (the Fourier--Bohr transform over $\Z_+(\infty)$) is already described in point 1.2.

It is worth mentioning that, in fact, the history of ``representation properties'' of the dilations $D_nf$ (completeness, basis properties, the series $\sum c_nD_nf$ convergence, etc) starts as early as in 1859 (with B.~Riemann and P.~Tchebyshev) and contains many interesting approaches and results, see for example \cite{Nik2023} and \cite{Nik2026} for a review. Moreover, due to results of B.~Nyman \cite{Nym1950} and L.~B\'aez-Duarte \cite{Bae2003}, the DCP is closely related to the Riemann Hypothesis.

Asymptotic properties of the dilated functions $f(nx)$ are also important in ergodic theory, see \cite{BeW2014}.

\bigskip
\begin{center}\textbf{2. Wiener algebras and free polynomials.}\end{center}

\pt{2.1. The Wiener algebras and free functions.}

\pt{2.1(A) The Wiener algebra of a domain.} Let $\Omega$ be a bounded, complete logarithmically convex Reinhardt domain in $\C^N$ or $\C^\infty$, i.e.\ a bounded open subset such that 1) $(\zeta_j)\in\Omega\longmapsto(z_j\zeta_j)\in\Omega$ for every $z_j\in\C$ having $|z_j|\le1$, $\forall j$, and 2) the set $\log|\Omega|=:\{(\log|\zeta_j|):\zeta\in\Omega\}$ is convex in $\R^N$ (or $\R^\infty$). In finite dimensions, by the maximum principle, any function $F$ holomorphic in $\Omega$ and continuous on $\overline\Omega$ attains its maximum modulus on $\partial\Omega$. In the infinite-dimensional case, the arguments involving holomorphy and maxima are understood on the finite-dimensional sections, with power series interpreted on their domains of absolute convergence.

Examples of such domains are polydiscs $\D^N$ and $\ell^p$-balls $\B^N_p$, $1\le p<\infty$, as well as their $\C^\infty$-analogues.

\emph{The Wiener space over $\Omega$} consists (by definition) of all power series ``absolutely bounded'' in $\Omega$,
\[
W(\Omega)=\Big\{F(\zeta)=\sum_{\alpha\ge0}c_\alpha\zeta^\alpha:\ \|F\|_{W(\Omega)}=:\sup_{\zeta\in\Omega}\sum_{\alpha\ge0}|c_\alpha\zeta^\alpha|<\infty\Big\};
\]
we write $c_\alpha=\wh F(\alpha)$, $\alpha\in\Z_+(\infty)$.

Sometimes, we use also the following ``little Wiener algebra of $\Omega$''
\[
w(\Omega)=\Big\{F(\zeta)=\sum_{\alpha\ge0}c_\alpha\zeta^\alpha:\ \|F\|_{w(\Omega)}=:\sum_{\alpha\ge0}|c_\alpha|\,\|\zeta^\alpha\|_\infty<\infty\Big\},
\]
where $\|f\|_\infty=\sup_\Omega|f(\zeta)|$, as well as the closure of the algebra $\Pp=\Pp[\C^N]$ (or $\Pp[\C^\infty]$) of polynomials in $W(\Omega)$,
\[
W_0(\Omega)=\clos_{W(\Omega)}\Pp .
\]
Clearly, $W(\Omega)$, $W_0(\Omega)$ and $w(\Omega)$ are unital Banach algebras ($w(\Omega)\subset W_0(\Omega)\subset W(\Omega)$), and the maximal ideal space of the two latter is $\Delta(W_0(\Omega))=\Delta(w(\Omega))=\overline\Omega$, where the characters corresponding to the points of $\overline\Omega$ are the evaluations. (Indeed, a character $\chi$ satisfies $|\chi(\zeta^\alpha)|\le\|\zeta^\alpha\|_\infty$ for all $\alpha$, and $\overline\Omega$ coincides with its monomial hull, see \cite{Sha1992}.) Precisely, for every $F\in W(\Omega)$, the function $\zeta\longmapsto\sum_{\alpha\ge0}|\wh F(\alpha)\zeta^\alpha|$ is (pluri)subharmonic in $\Omega$, and hence the norm $\|F\|_{W(\Omega)}$ is the supremum over the (distinguished) boundary $\partial\Omega$. If $\zeta\in\partial\Omega$, $\sum_{\alpha\ge0}|\wh F(\alpha)(r\zeta)^\alpha|\nearrow\sum_{\alpha\ge0}|\wh F(\alpha)|\cdot|\zeta^\alpha|$ as $r\nearrow1$ so that the last series converges, which implies the existence of the radial limit $\lim_{r\nearrow1}\sum_{\alpha\ge0}\wh F(\alpha)(r\zeta)^\alpha=\sum_{\alpha\ge0}\wh F(\alpha)\zeta^\alpha$. Moreover, the last series is absolutely convergent. For $F\in W_0(\Omega)$, $F$ extends continuously to $\overline\Omega$.

Notice that \emph{for the ISL $X$ having $\D^N\subset\D^N_{X'}\subset\overline\D^N$ all three algebras coincide for $\Omega=\D^N_{X'}$, $W(\Omega)=W_0(\Omega)=w(\Omega)$}, and coincide with the classical Wiener algebra of power series absolutely converging on $\T^N$.

Also, when we speak on the polydiscs $\D^N$, we can in the same way mean polydiscs with different polyradii $(r_1\D)\times\dots\times(r_N\D)$.

The algebra $W(\Omega)$ has already appeared in the studies of the so called ``Bohr radius'' of function spaces, but it was not regarded specifically on its own, not speaking on applications for the cyclicity phenomenon. For the Bohr radius, see an interesting survey \cite{Boa2000}.

\pt{2.1(B) Some motivations for $W_0(\Omega)$.} In what follows, we use the Wiener algebras for getting some cyclicity criteria in the ISL $BX$ containing $W(\Omega)$. Namely, if $W(\Omega)\subset BX$ the weak $\sigma_*$-cyclicity of a function $F$ in $W(\Omega)$ implies its $\sigma_*$-cyclicity in $BX$, and if $X$ is reflexive (then polynomials are automatically dense in $BX$) the norm cyclicity as well. However, speaking on the norm cyclicity, we cannot -- in general -- mean the space $W(\Omega)$ itself because, as we will see below, for many domains $\Omega$ this algebra is nonseparable. This is why we need its polynomially generated subalgebra $W_0(\Omega)$.

If $W(\Omega)=W=B\ell^1(\Z_+^N)$, where the polynomials are, of course, dense, the norm cyclicity can also occur (but it does not coincide with the $\sigma_*$-cyclicity).

\begin{stmt}{2.1(C) Proposition.}
Let $\Omega\subset\C^N$, $N>1$, be a (bounded) domain as in 2.1(A) such that $\overline\Omega$ is strictly convex in $\C^N$ (for example, $\Omega=\B^N_p$, $1<p<\infty$). Then the algebra $W(\Omega)$ contains a subspace isomorphic to $\ell^\infty$, and so is not separable.
\end{stmt}

\begin{proof}
Put $K=|\overline\Omega|$. Choose distinct points $u_k\in\partial\Omega\cap(0,\infty)^N$ converging to a point different from each $u_k$, and pairwise disjoint relative neighborhoods $U_k$ of $u_k$ in $K$. Such points can be obtained by taking the boundary points on distinct positive rays. By strict convexity, a supporting real linear form at $u_k$ has its maximum on $\overline\Omega$ only at $u_k$. By the Reinhardt symmetry and the positivity of the coordinates of $u_k$, its coefficients can be taken real and nonnegative: invariance under coordinate rotations forces the imaginary parts to vanish, and completeness gives nonnegative real coefficients. Normalize the resulting form $\ell_k$ so that $\ell_k(u_k)=1$. Then $0\le\ell_k(t)\le1$ on $K$, with equality to $1$ only at $u_k$. By compactness we can choose strictly increasing integers $n_k$ so that
\[
\sup_{t\in K\setminus U_k}\ell_k(t)^{n_k}\le2^{-k}.
\]
Since the $U_k$ are disjoint, $\sum_k\ell_k(t)^{n_k}\le2$ for every $t\in K$. The homogeneous polynomials $\ell_k(\zeta)^{n_k}$ have nonnegative coefficients and distinct degrees. Consequently, for $F(\zeta)=\sum_k A_k\ell_k(\zeta)^{n_k}$, $(A_k)\in\ell^\infty$, the majorant at $t=|\zeta|$ is $\sum_k|A_k|\ell_k(t)^{n_k}$. The upper estimate just proved and evaluation of the majorant at $u_j$ give
\[
\|(A_k)\|_{\ell^\infty}\le\|F\|_{W(\Omega)}\le2\|(A_k)\|_{\ell^\infty}.
\]
This proves the proposition. In the ball case one can, moreover, choose the degrees in a geometric progression, as the following explicit construction shows.

For the ball $\Omega=\B^2_2$, $|\overline\Omega|=\{(a,b):\ a,b\ge0,\ a^2+b^2\le1\}$. Let $\T=\{t\in\R^2:|t|=1\}$ and $\T_+=\{t\in\T:\ t_1,t_2>0\}$.

\emph{Reduction.} Suppose we can find a sequence $u_k=(a_k,b_k)\in\T_+$ and naturals $n_k$, $n_k<n_{k+1}$, such that
\begin{equation}\label{eq:sumC}
\sum_{k\ge1}\big(t,u_k\big)^{n_k}\le C<\infty\qquad(\forall t\in\overline{\T}_+),
\end{equation}
where $(t,u)=t_1u_1+t_2u_2$. Then we can get the claim as follows. Consider functions $F$ on $\B^2_2$ defined as
\[
F(\zeta)=\sum_{k\ge1}A_k(\zeta,u_k)^{n_k},\qquad\zeta=(\zeta_1,\zeta_2)\in\B^2_2,\ (A_k)\in\ell^\infty .
\]
For every $k\ge1$, the mapping $\zeta\longmapsto(\zeta,u_k)=a_k\zeta_1+b_k\zeta_2$ is a linear form on $\C^2$, and $\zeta\longmapsto(\zeta,u_k)^{n_k}$ is a homogeneous polynomial of degree $n_k$ having positive coefficients. Since the degrees $n_k$ are distinct, there are no cancellations between different $k$ in the Taylor coefficients, and for $|\zeta|=(|\zeta_1|,|\zeta_2|)$
\[
\sum_{\alpha\ge0}|\wh F(\alpha)\zeta^\alpha|=\sum_{k\ge1}|A_k|\cdot(|\zeta|,u_k)^{n_k}.
\]
An upper estimate for $\|F\|_{W(\Omega)}$ follows: for $\zeta\in\B^2_2$ write $|\zeta|=\rho t$ with $0\le\rho\le1$, $t\in\overline\T_+$; then $(|\zeta|,u_k)^{n_k}\le(t,u_k)^{n_k}$ and
\[
\sum_{\alpha\ge0}|\wh F(\alpha)\zeta^\alpha|\le\Big(\sup_{k\ge1}|A_k|\Big)\sum_{k\ge1}(t,u_k)^{n_k}\le C\,\|(A_k)\|_{\ell^\infty},
\]
so that $\|F\|_{W(\Omega)}\le C\|(A_k)\|_{\ell^\infty}$. On the other hand, taking $\zeta=u_j\in\partial\B^2_2$, for every $j\ge1$,
\[
\sum_{\alpha\ge0}|\wh F(\alpha)u_j^\alpha|=\sum_{k\ge1}|A_k|\cdot(u_j,u_k)^{n_k}\ge|A_j|,
\]
and so $\|F\|_{W(\Omega)}\ge\|(A_k)\|_{\ell^\infty}$. Hence $(A_k)\mapsto F$ is an isomorphism of $\ell^\infty$ onto a subspace of $W(\Omega)$, and the claim follows.

\emph{Construction of a sequence $(u_k)$ satisfying \eqref{eq:sumC}.} In fact, $(u_k)$ may be a rather arbitrary monotone sequence of distinct points of $\T_+$ converging to a limit. For simplicity, we deal with the following special choice of sequences:
\[
u_k=(a_k,b_k),\quad a_k=1-q^k,\quad a_k^2+b_k^2=1,
\]
so $b_k=q^{k/2}(2-q^k)^{1/2}$ where $0<q<4/\pi^2$ (say, $q=1/4$). Write $u_k=(\cos\theta_k,\sin\theta_k)$, $0<\theta_k<\pi/2$; then $2\sin^2(\theta_k/2)=1-\cos\theta_k=q^k$, i.e.\ $\theta_k=g(q^{k/2})$ with $g(x)=2\arcsin(x/\sqrt2)$. Since $x\le\arcsin x\le\pi x/2$ on $[0,1]$, we have $\sqrt2\,q^{k/2}\le\theta_k\le(\pi/\sqrt2)\,q^{k/2}$, and for the gaps $\delta_k=\theta_k-\theta_{k+1}$
\[
\delta_k\ge m\,q^{k/2},\qquad m=\sqrt2-(\pi/\sqrt2)q^{1/2}>0 .
\]
Moreover, the gaps decrease, $\delta_{k+1}\le q^{1/2}\delta_k$: indeed $g$ is convex (so $g'$ increases) and $\delta_{k+1}=\int_{q^{k/2+1}}^{q^{k/2+1/2}}g'(s)\,ds=q^{1/2}\int_{q^{(k+1)/2}}^{q^{k/2}}g'(q^{1/2}r)\,dr\le q^{1/2}\delta_k$.

The exponents $n_k$ will satisfy
\[
n_{k+1}>n_k\ge\frac{8k}{m^2q^k}.
\]
In particular, the choice $n_k=Q^k$ for a sufficiently large integer $Q>1$ ($Q\ge(1+8/m^2)/q$ suffices, by $P^k\ge1+k(P-1)$ for $P=Qq$) is possible (which makes $F$ to be a classical Hadamard lacunary series in homogeneous polynomials). Then $n_k\delta_k^2\ge8k$.

\emph{Verification of \eqref{eq:sumC}.} Let $t=(\cos\theta,\sin\theta)$, $0\le\theta\le\pi/2$. Then $(t,u_j)=\cos(\theta-\theta_j)\ge0$, and, since $(\log\cos x)''=-1/\cos^2x\le-1$, $\cos x\le e^{-x^2/2}$ for $|x|<\pi/2$; so
\[
(t,u_j)^{n_j}\le\exp\big(-n_j(\theta-\theta_j)^2/2\big)\le1 .
\]
If $\theta=0$, then $(t,u_j)^{n_j}=(1-q^j)^{n_j}\le e^{-q^jn_j}\le e^{-8j/m^2}\le e^{-j}$ and the sum does not exceed $1/(e-1)$. If $\theta>0$, let $j_0$ be an index for which $|\theta-\theta_j|$ is minimal. For $j\ne j_0$ we have $|\theta-\theta_j|\ge\frac12|\theta_j-\theta_{j_0}|$ (triangle inequality and minimality), and $|\theta_j-\theta_{j_0}|\ge\delta_j$ (for $j<j_0$: $\theta_j-\theta_{j_0}\ge\theta_j-\theta_{j+1}=\delta_j$; for $j>j_0$: $\theta_{j_0}-\theta_j\ge\delta_{j_0}\ge\delta_j$ since the gaps decrease). Hence for $j\ne j_0$
\[
(t,u_j)^{n_j}\le\exp\big(-n_j\delta_j^2/8\big)\le e^{-j},
\]
and
\[
\sum_{j\ge1}(t,u_j)^{n_j}\le1+\sum_{j\ge1}e^{-j}=\frac e{e-1}=:C,
\]
which is \eqref{eq:sumC} (for $t$ in the open arc; at the endpoints it follows by continuity of each term). The proof is finished. $\bullet$
\end{proof}

\pt{2.1(D) Some embedding properties of $W(\D^N_{X'})$, $X$ being an ISL.} The cases important for this paper are the Hardy-type spaces $BX=B\ell^p(\Z_+^N,\alpha^s)$, where $\D^N_{X'}=\D^N$ or $\overline\D^N$, and $BX=\DA^p_s$ where $\D^N_{X'}=\B^N_{p'}$ or $\overline\B^N_{p'}$.

(1) In the case $\Omega=\D^N$ (or $\D^\infty_{p'}$), we have $\T^N\subset\overline\Omega$, and so $W(\Omega)=w(\Omega)=W_0(\Omega)=W$, the classical Wiener algebra with the norm $\|F\|_W=\sum_{\alpha\ge0}|c_\alpha|<\infty$.

(2) $w(\Omega)\subset BX\iff\|\zeta^\alpha\|_{BX}\le C\|\zeta^\alpha\|_{W(\Omega)}=C\sup_\Omega|\zeta^\alpha|$ ($\forall\alpha$) (in the case $\Omega=\D^N$, $\|\zeta^\alpha\|_{W(\Omega)}=1$).

(3) If for an ISL $X$, $BX$ is an algebra, then $BX\subset W(\Omega)$ where $\Omega=\D^N_{X'}$.

Indeed, in the algebra case, $BX\subset C(\Delta)=C(\overline\Omega)$, so that for any $F\in BX$ and any numbers $z_\alpha$, $|z_\alpha|=1$, we have, for every $\zeta\in\Omega$,
\[
\Big|\sum_{\alpha\ge0}z_\alpha\wh F(\alpha)\zeta^\alpha\Big|\le C\Big\|\sum_{\alpha\ge0}z_\alpha\wh F(\alpha)\zeta^\alpha\Big\|_{BX}=C\Big\|\sum_{\alpha\ge0}\wh F(\alpha)\zeta^\alpha\Big\|_{BX},
\]
and then varying $z_\alpha$, $\sum_{\alpha\ge0}|\wh F(\alpha)\zeta^\alpha|\le C\|F\|_{BX}$, which means $\|F\|_{W(\Omega)}\le C\|F\|_{BX}$. The claim follows. $\bullet$

(4) If for an ISL $X$, the domain $\Omega=\D^N_{X'}$ is open, then $BX$ cannot be included into $W(\Omega)$.

Indeed, for two ISL $Y$ and $X$, the inclusion $BX\subset BY$ implies $\D^N_{Y'}\subset\D^N_{X'}$. Taking into account that $\D^N_{W(\Omega)}=\overline\Omega$ is not included in $\Omega=\D^N_{X'}$, we get the property. $\bullet$

\pt{2.1(E) Free functions and polynomials.} Let $\Omega$ be a Reinhardt domain as in 2.1(A). A function $F\in W(\Omega)$ \emph{is called free} (in $\Omega$) if
\[
F(\Omega)=\wh F(0)+R_F\cdot\D,\quad\text{where}\quad R_F=\|F-\wh F(0)\|_{W(\Omega)}>0
\]
($\D$ is the open unit disc; nonzero constants are invertible and are not called free).

This definition develops the one from \cite{Nik2026} where it is introduced for the case $\Omega=\D^\infty_{X'}$ and an ISL $X$ satisfying $\D^N\subset\D^N_{X'}\subset\overline\D^N$ for every $N\ge1$ (for example, for $\Omega=\D^\infty_{p'}$, $1\le p\le\infty$). It is clear that $F$ is free if and only if its part without constant term $G=F-\wh F(0)$ is free.

As it is already mentioned in 2.1(A), for an arbitrary $F\in W(\Omega)$ and $\lambda\in\partial\Omega$ the series $\sum_{\alpha\ge0}\wh F(\alpha)\lambda^\alpha$ converges absolutely, $F(\lambda)=\lim_{r\nearrow1}F(r\lambda)$ is the radial limit, and $|F(\lambda)|\le\|F\|_{W(\Omega)}$ for every $\lambda\in\overline\Omega$. Moreover, $|F(\zeta)-\wh F(0)|<R_F$ for every $\zeta\in\Omega$ (if $F\not\equiv\wh F(0)$; recall that $\Omega$ is open and complete), so that always $F(\Omega)\subset\wh F(0)+R_F\cdot\D$. If the terms $\wh F(\alpha)\zeta^\alpha$ are sufficiently ``free'' (independent) of each other one gets the equality $G(\Omega)=R_G\cdot\D$, $G=F-\wh F(0)$.

As in \cite{Nik2026}, the principal reason to consider the class of free functions is their simple relations with the cyclicity property in $W(\Omega)$. The corresponding theorem will be proved in subsection 2.2 below, but first we list a few useful properties of free functions/polynomials.

\pt{2.1(F) A few properties of free functions} (see also Comments 2.1(L) and 2.1(O) below).

(1) \emph{Powers of a free function with zero constant term are free:} Indeed, if $F$ is free and $\wh F(0)=0$, then $\|F\|_W=\|F\|_{H^\infty}$ and so, for every $k\ge1$, $\|F\|^k_{H^\infty}=\|F^k\|_{H^\infty}\le\|F^k\|_W\le\|F\|^k_W=\|F\|^k_{H^\infty}$, so that $\|F^k\|_W=\|F\|^k_W$; on the other hand, $F^k(\Omega)=\{\lambda^k:\lambda\in F(\Omega)\}=\|F\|^k_W\D$. So, $F^k$ is free. $\bullet$

(2) \emph{Every polynomial is a linear combination of free ones.} Indeed, any monomial $\zeta\mapsto\zeta^\alpha$ is free; moreover, every homogeneous polynomial of degree $m$ is a linear combination of powers of linear forms $(\sum_{j=1}^Nc_j\zeta_j)^m$ (the latter are obviously free); see \cite{Pra2004}, theorem 19.3.

(3) \emph{The only free functions in $\D$ (in one variable) with $F(0)=0$ are monomials $F(z)=az^k$:} Indeed, suppose $F=\sum_{k\ge1}c_kz^k$ is free and, say, $\|F\|_W=\|F\|_{H^\infty}=1$ (for a normalization). Without loss of generality, we can suppose $c_k\ge0$ ($\forall k$) (since, in any case, there exists a point $z\in\T$ such that $\sum_{j\ge1}c_jz^j=\lambda$, $|\lambda|=1$, so that $\sum_{j\ge1}\overline\lambda c_jz^j=1$, which implies that all $\overline\lambda c_jz^j$ are real and non-negative; so we can replace $F(\zeta)$ by $\overline\lambda F(z\zeta)$). Moreover, for every $z\in\D$, $|F(z)|\le|z|<1$. On the boundary $z=e^{it}$, for $t/\pi\notin\mathbb Q$, the ratio $z^k/z^n$ cannot be real for $k\ne n$. Supposing $c_kc_n\ne0$ we obtain $|c_kz^k+c_nz^n|<c_k+c_n$ which implies $|F(z)|<\sum_{j\ge1}c_j=1$. Consequently, $F(\overline\D)\cap\T$ is at most countable, in the contradiction with $F(\overline\D)=\overline\D$. Hence, $F$ is a monomial. $\bullet$

See also 2.1(L), 2.1(O) below.

\pt{2.1(G) Free polynomials through the matrix of the Fourier spectrum.} Let $F$ be a polynomial in $\C^N$ and $\sigma(F)=\{\alpha\in\Z_+^N:\wh F(\alpha)\ne0\}$ \emph{its Fourier spectrum} (a finite subset of $\Z_+^N$).

Below, we present a characterization of free polynomials in a domain $\Omega$ in terms of $\sigma(F)$, the vector of arguments $\arg\wh F(\alpha)$, $\alpha\in\sigma(F)$ and (of course) $\Omega$. We start with $\Omega=\D^N$.

\begin{stmt}{2.1(H) Theorem.}
Let $F$ be a polynomial in $\C^N$ having $F(0)=0$ and written in the form $F(\zeta)=\sum_{k=1}^mc_k\zeta^{\alpha_k}$, $\{\alpha_k\}=\sigma(F)$, and $c_k=|c_k|e^{i\theta_k}$ ($\theta_k$ are defined $\bmod\,2\pi$). The following are equivalent.

(1) $F$ is free in $\D^N$.

(2) (a) $\1=(1,\dots,1)\in A\R^N$, and (b) $\theta=(\theta_k)_k\in A\R^N+2\pi\Z^m$, i.e.\ $\theta\in A\R^N\pmod{2\pi\Z^m}$, where
\[
A=(\alpha_{k,j})_{k,j},\quad1\le k\le m,\ 1\le j\le N\quad((\alpha_{kj})_{1\le j\le N}=\alpha_k).
\]
\end{stmt}

\textbf{Remark.} It follows from the proof below that \emph{properties (2) are sufficient for freedom in an arbitrary domain $\Omega$} (always as in 2.1(A)).

\begin{proof}
(1)$\Rightarrow$(2). Since $F(\overline\D^N)=R_F\cdot\overline\D$, $R_F=\|F\|_W=\sum_k|c_k|$, for every $\varphi\in\R$ there exists $\lambda\in\overline\D^N$, $\lambda=(\lambda_j)$, $\lambda_j=|\lambda_j|e^{i\Theta_j}$ ($\Theta_j\in\R$) such that $e^{i\varphi}R_F=F(\lambda)$, i.e.
\[
R_F=e^{-i\varphi}\sum_{k=1}^mc_k\lambda^{\alpha_k}\le\max_{\zeta\in\overline\D^N}\sum_{k=1}^m|c_k\zeta^{\alpha_k}|=R_F .
\]
It follows that $\sum_ke^{-i\varphi}c_k\lambda^{\alpha_k}=\sum_k|e^{-i\varphi}c_k\lambda^{\alpha_k}|$, and so $e^{-i\varphi}c_k\lambda^{\alpha_k}$ are real and non-negative ($\forall k$); moreover $|\lambda^{\alpha_k}|=1$ since $\sum_k|c_k||\lambda^{\alpha_k}|=\sum_k|c_k|$, and so $c_k\lambda^{\alpha_k}\ne0$. It implies
\[
-\varphi+\theta_k+\sum_j\alpha_{k,j}\Theta_j=2\pi n_k\quad(\forall k),
\]
where $n_k=n_k(\varphi)$ are integers. It means that the vector $(2\pi n_k+\varphi-\theta_k)_{k=1}^m$ belongs to the range $A\R^N$ for all $\varphi\in\R$.

Taking into account that $\varphi$ is a continuous parameter and the vector $(n_k)\in\Z^m$ takes countably many values, there exist at least two distinct values $\varphi_1\ne\varphi_2$ with the same vector $(n_k)$, $n_k=n_k(\varphi_1)=n_k(\varphi_2)$. Hence, $(\varphi_1-\varphi_2)\1\in A\R^N$, and so the whole line $\{t\1:t\in\R\}$ is in $A\R^N$.

It implies that $(\theta_k)$ also belongs to $A\R^N\pmod{2\pi\Z^m}$, which finishes the proof.

(2)$\Rightarrow$(1) \emph{and the Remark.} Let $\Omega$ be any domain as in 2.1(A) and $R_F=\|F\|_{W(\Omega)}=\max_{\overline\Omega}\sum_k|c_k\zeta^{\alpha_k}|$ be attained at $\lambda\in\overline\Omega$. Clearly, $F(\Omega)\subset R_F\cdot\D$. Conversely, let $\varphi\in\R$ and $(\Theta_j)$ be a solution of the system
\[
-\varphi+\theta_k+\sum_j\alpha_{k,j}\Theta_j=2\pi n_k\quad(\forall k)
\]
(for certain $n_k$; it exists by (2): $\varphi\1\in A\R^N$ by (a) and $\theta\in A\R^N+2\pi\Z^m$ by (b)). Put $\lambda'_j=|\lambda_j|e^{i\Theta_j}\in\overline\Omega$. Then $\sum_k|c_k\lambda'^{\alpha_k}|=R_F$, all the terms $c_k\lambda'^{\alpha_k}$ have the argument $\varphi$, and for every $r$, $0\le r<1$, $r\lambda'\in\Omega$ and
\[
F(r\lambda')=\sum_{k=1}^me^{i\varphi}|c_k\lambda^{\alpha_k}|r^{|\alpha_k|}=:R(r)e^{i\varphi}.
\]
When varying $r$, $0\le r<1$, the radius $R(r)$ takes all values in $[0,R_F)$. It follows $F(\Omega)\supset R_F\cdot\D$, and so $F$ is free. $\bullet$
\end{proof}

Before considering arbitrary domains $\Omega$ (always as described in 2.1(A) above), we show some examples of unexpected complications coming from the geometry of (even very common) domains.

\pt{2.1(I) Example.} Let $\Omega=\B^2_q$, $1\le q<\infty$, and $F(\zeta)=\zeta_1^{2m}+\zeta_2^{2m}+i\zeta_1^k\zeta_2^k$ where $k>m\ge q$. \emph{Then $F$ is free in $\B^2_q=\{\zeta=(\zeta_1,\zeta_2):|\zeta_1|^q+|\zeta_2|^q<1\}$ but the condition (a) of Theorem 2.1(H) is not fulfilled (and, for odd $m$, neither is (b)).}

Indeed, for $\zeta\in\B^2_q$,
\[
|F(\zeta)|\le|\zeta_1^{2m}|+|\zeta_2^{2m}|+|\zeta_1^k\zeta_2^k|\le\big(|\zeta_1^m|+|\zeta_2^m|\big)^2\le\big(|\zeta_1|^q+|\zeta_2|^q\big)^2<1,
\]
so that $F(\B^2_q)\subset\D$ and also $R_F=\|F\|_{W(\Omega)}=1$. Also $\D=F\big((0,\zeta_2):|\zeta_2|<1\big)\subset F(\B^2_q)$. It also follows that $F$ is free in $\Omega$.

On the other hand, in the notation of Theorem 2.1(H), $\theta_1=\theta_2=0$, $\theta_3=\pi/2$ and $\alpha_1=(2m,0)$, $\alpha_2=(0,2m)$, $\alpha_3=(k,k)$. It follows that the equation $AX=(1,1,1)$ has no solutions (it would give $X_1=X_2=1/2m$ and $k/m=1$); and, for odd $m$, the equation $AY=(2\pi n_1,2\pi n_2,\pi/2+2\pi n_3)$ would give $2k(n_1+n_2)=m(1+4n_3)$, impossible for parity reasons. $\bullet$

One of the obstacles to get (a)--(b) in above Example is that there is in $F$ an ``inessential part'' which can be ignored still staying free. We avoid this tricky situation with the following definition.

\pt{2.1(J) Definition (All Terms Matter, ATM).} Let $F$ be a polynomial in $\Omega$ (always as defined in 2.1(A)) having $F(0)=0$ and written in the form $F(\zeta)=\sum_{k=1}^mc_k\zeta^{\alpha_k}$, $\sigma(F)=\{\alpha_k:1\le k\le m\}$ being its Fourier spectrum. We write $F_\sigma$ for a part of $F$ over $\sigma\subset\sigma(F)$,
\[
F_\sigma(\zeta)=\sum_{k:\ \alpha_k\in\sigma}c_k\zeta^{\alpha_k}.
\]
$F$ is called \emph{an $ATM(\Omega)$-polynomial} if $\|F\|_{W(\Omega)}>\|F_\sigma\|_{W(\Omega)}$ for every $\sigma\ne\sigma(F)$, $\sigma\subset\sigma(F)$.

Observe that the polynomial $F$ from Example 2.1(I) is not in $ATM(\B^N_q)$, but every polynomial is in $ATM(\D^N)$.

\begin{stmt}{2.1(K) Theorem.}
Let $\Omega$ be a Reinhardt domain in $\C^N$ as in 2.1(A), and $F\in ATM(\Omega)$ having $F(0)=0$ and written in the form $F(\zeta)=\sum_{k=1}^mc_k\zeta^{\alpha_k}$, $\{\alpha_k\}=\sigma(F)$, and $c_k=|c_k|e^{i\theta_k}$ ($\theta_k$ are defined $\bmod\,2\pi$). The following are equivalent.

(1) $F$ is free in $\Omega$.

(2) (a) $\1=(1,\dots,1)\in A\R^N$, and (b) $\theta=(\theta_k)_k\in A\R^N\pmod{2\pi\Z^m}$,

where as above $A=(\alpha_{k,j})_{k,j}$, $1\le k\le m$, $1\le j\le N$ ($(\alpha_{kj})_{1\le j\le N}=\alpha_k$).

\emph{In particular, the definition of the ``freedom'' for $ATM(\Omega)$ polynomials does not depend on the domain $\Omega$.}
\end{stmt}

\begin{proof}
Due to Remark in 2.1(H), it suffices to show that (1)$\Rightarrow$(2).

Since $F(\overline\Omega)\supset R_F\cdot\overline\D$ (by compactness) and $|F|\le R_F$ on $\overline\Omega$, for every $\varphi\in\R$ there exists $\lambda\in\overline\Omega$, $\lambda=(\lambda_j)$, $\lambda_j=|\lambda_j|e^{i\Theta_j}$ ($\Theta_j\in\R$) such that $e^{i\varphi}R_F=F(\lambda)$, i.e.
\[
R_F=e^{-i\varphi}\sum_{k=1}^mc_k\lambda^{\alpha_k}\le\max_{\zeta\in\overline\Omega}\sum_{k=1}^m|c_k\zeta^{\alpha_k}|=R_F .
\]
Moreover, since $F\in ATM(\Omega)$, $c_k\lambda^{\alpha_k}\ne0$ for every $k$ (otherwise $R_F=\sum_{k}|c_k\lambda^{\alpha_k}|\le\|F_\sigma\|_{W(\Omega)}<\|F\|_{W(\Omega)}$ for $\sigma=\{\alpha_k:c_k\lambda^{\alpha_k}\ne0\}\ne\sigma(F)$). It follows that $\sum_ke^{-i\varphi}c_k\lambda^{\alpha_k}=\sum_k|e^{-i\varphi}c_k\lambda^{\alpha_k}|$, and so $e^{-i\varphi}c_k\lambda^{\alpha_k}$ are real and non-negative ($\forall k$). It follows
\[
-\varphi+\theta_k+\sum_j\alpha_{k,j}\Theta_j=2\pi n_k\quad(\forall k),
\]
where $n_k=n_k(\varphi)$ are integers.

The rest of the proof literally repeats those of 2.1(H). $\bullet$
\end{proof}

\pt{2.1(L) Comments.} (1) Below, we refer to $A$ as \emph{the matrix of the Fourier spectrum of $F$}.

(2) The condition $\1\in A\R^N$ is \emph{sufficient} for having at least one free polynomial $F$ with $\sigma(F)=\{\alpha_k\}$ (and necessary for $\Omega=\D^N$ or for $ATM(\Omega)$ polynomials). Indeed, \emph{due to Remark in 2.1(H)}, if it is fulfilled, \emph{any polynomial $F(\zeta)=\sum_{k=1}^mc_k\zeta^{\alpha_k}$ with $c_k>0$ is free}. Every power of such $F$ is again a free polynomial.

(3) It is interesting to note that the characterization given by the theorem means that a free $F$ is \emph{a kind of ``quasi-homogeneous polynomial on the torus $\T^N$''}, in the following sense: a rational solution $(\Theta_j)$ of the system $\sum_j\alpha_{k,j}\Theta_j=1$ ($\forall k$) exists (by the Gauss--Jordan elimination method, see for example \cite{Lay1997}) so that $\sum_j\alpha_{k,j}d_j=D$ ($\forall k$) with a certain natural $D$ and an integer vector $d=(d_j)$. For $\zeta\in\T^N$, this gives $F(\zeta^d)=\sum_{k=1}^mc_k\big(\prod_j\zeta_j^{d_j\alpha_{k,j}}\big)$ which is a homogeneous Laurent polynomial of degree $D$ (the integers $d_j$ need not be nonnegative).

\pt{2.1(M) Free Fourier spectra.} Now, we can derive the main result of \cite{Nik2026} on the ``free Fourier spectra''. Recall that a subset $\sigma\subset\Z_+^N\setminus\{0\}$ is called $\D^N$-\emph{free Fourier spectrum} if all polynomials $F$ with $F\ne0$, $\sigma(F)\subset\sigma$ are free over $\D^N$ (equivalently, satisfy (a)--(b) of 2.1(H); then they are free in every $\Omega$).

\begin{stmt}{2.1(N) Theorem (\cite{Nik2026}).}
Given a finite subset $\sigma\subset\Z_+^N\setminus\{0\}$, $\sigma=\{\alpha_1,\dots,\alpha_m\}$, the following are equivalent.

(1) $\sigma$ is a free Fourier spectrum.

(2) $m\le N$ and $A\R^N=\R^m$ where $A=A_\sigma=(\alpha_{k,j})_{1\le k\le m;\,1\le j\le N}$ is the matrix of $\sigma$ (i.e.\ the vectors $\alpha_k$ are linearly independent over $\R$).
\end{stmt}

\begin{proof}
(1)$\Rightarrow$(2). Taking any polynomial $F$ with $\sigma(F)=\sigma$, we obtain from Theorem 2.1(H) that $\theta=(\theta_1,\dots,\theta_m)\in A\R^N\pmod{2\pi\Z^m}$, where $\theta$ is the vector of the arguments of $\wh F(\alpha_k)$, $1\le k\le m$. Since $\theta$ is an arbitrary vector in $\R^m$, $\R^m$ is a countable union of the translates $A\R^N+2\pi Z$, $Z\in\Z^m$, of a subspace, which is only possible if $A\R^N=\R^m$; we get (2).

Implication (2)$\Rightarrow$(1) is also clear from 2.1(H). $\bullet$
\end{proof}

\pt{2.1(O) Comments.} (1) \emph{Circulant Fourier spectra.} This is the simplest source of free Fourier spectra showed in \cite{Nik2026}.

Namely, let $\alpha=(\alpha_1,\dots,\alpha_N)$ be a non-zero multiindex, $\alpha\in\Z_+^N$, and denote $S_N(x_1,\dots,x_N)=:(x_N,x_1,\dots,x_{N-1})$ the $N$-cyclic shift on $\Z_+^N$. A \emph{circulant spectrum} $\sigma(\alpha)$ is defined as
\[
\sigma(\alpha)=\{\alpha_k=S_N^{k-1}\alpha:\ 1\le k\le N\}.
\]
Polynomials $F$ with $\sigma(F)\subset\sigma$ are \emph{homogeneous} of the degree $d=|\alpha|\ge1$:
\[
F=\sum_{k=1}^Na_k\zeta^{\alpha_k}=\sum_{k=0}^{N-1}a_{k+1}\prod_{j=1}^N\zeta_{j+k}^{\alpha_j},
\]
with $|\alpha_k|=|\alpha|$ for every $k$ (the indexing of $\zeta_i$ is $N$-periodic).

A circulant spectrum $\sigma(\alpha)$ (consisting of $N$ distinct multiindices) is free, if and only if, the \emph{generating polynomial} $p_\alpha(z)=:\sum_{j=1}^N\alpha_jz^{j-1}$ does not vanish on the cyclic circle group $G(N)$
\[
G(N)=\{\epsilon_N^k:\ 1\le k\le N\},\quad\epsilon_N=e^{2\pi i/N},
\]
$p_\alpha(\epsilon_N^k)\ne0$, $\forall k$ (the matrix $A$ is the circulant with the first row $\alpha$, and its eigenvalues are $p_\alpha(\epsilon_N^k)$).

Several special cases of circulant spectra $\sigma(\alpha)$ are considered in \cite{Nik2026}, in particular multilinear ones corresponding to $\alpha=(\alpha_k)_{k=1}^N$ with $\alpha_k=1$ for $k\in J$ and $\alpha_k=0$ otherwise (where $J$ stands for a fixed subset in $\{1,\dots,N\}$). In this case,
\[
F(\zeta)=\sum_ka_k\prod_{j\in J}\zeta_{j+k},
\]
and the generating polynomial is $p_J=:p_{\alpha(J)}(z)=\sum_{j\in J}z^{j-1}$.

(2) \emph{Random Fourier spectra.} Referring to an important progress in the theory of random matrices (see for example \cite{JSS2021}, \cite{LiT2022}) and applying it in the context of the present Section, one can claim that

-- a random Fourier spectrum $A_N(\xi)=(\alpha_{k,j})_{1\le k,j\le N}$ of the size $N$ in $N$ variables having a limited degree $d=\max_{k,j}\alpha_{k,j}$ ($\alpha_{k,j}$ are independent copies of the same non-constant random variable $\xi$ with values in $\{0,\dots,d\}$) IS FREE with a probability $\mathbb P=1-\mathbb P(\det A_N(\xi)=0)$ which is (at least) exponentially close to $1$ as $N\to\infty$.

A few more details are given in \cite{Nik2026}.

(3) \emph{The size of free Fourier spectrum versus the size of just a free polynomial.} Observe that the size of free Fourier spectra $\sigma$ in $N$ variables is limited by $\#\sigma\le N$, whereas, following Comments 2.1(F) and 2.1(L), for fixed $N>1$, just free polynomials $F$ can have arbitrarily large Fourier spectrum $\sigma(F)$ (for example, $(\zeta_1+\dots+\zeta_N)^d$).

\pt{2.1(P) Complements: freedom in domains other than polydiscs.} Let $\Omega$ be as in 2.1(A), $F(\zeta)=\sum_{k=1}^mc_k\zeta^{\alpha_k}$, $F(0)=0$, $\Phi(\zeta)=\sum_k|c_k\zeta^{\alpha_k}|$, so that $R_F=\max_{\overline\Omega}\Phi$. For $\lambda\in\overline\Omega$ put $J(\lambda)=\{j:\lambda_j\ne0\}$, $K(\lambda)=\{k:\supp\alpha_k\subset J(\lambda)\}$ (the terms which do not vanish at $\lambda$) and $F_\lambda=\sum_{k\in K(\lambda)}c_k\zeta^{\alpha_k}$; a \emph{maximizer} is a point $\lambda\in\overline\Omega$ with $\Phi(\lambda)=R_F$.

\begin{stmt}{(1) Proposition.}
$F$ is free in $\Omega$ if and only if there is a maximizer $\lambda$ such that $F_\lambda$ satisfies (a)--(b) of Theorem 2.1(H) as a polynomial in the variables $\zeta_j$, $j\in J(\lambda)$ (that is, with the rows $k\in K(\lambda)$ and the columns $j\in J(\lambda)$ of the matrix $A$).
\end{stmt}
\begin{proof}
($\Leftarrow$) Repeat the proof of (2)$\Rightarrow$(1) in 2.1(H) with this $\lambda$: the numbers $\Theta_j$, $j\in J(\lambda)$, aligning all the terms of $F_\lambda$ exist for every $\varphi$, the other terms vanish at $\lambda$, and $R(r)$ takes all values in $[0,R_F)$.
($\Rightarrow$) For every $\varphi$ choose $\lambda_\varphi\in\overline\Omega$ with $F(\lambda_\varphi)=R_Fe^{i\varphi}$; it is a maximizer, and the terms not vanishing at $\lambda_\varphi$ satisfy $-\varphi+\theta_k+\sum_{j\in J}\alpha_{k,j}\Theta_j=2\pi n_k$, $k\in K=K(\lambda_\varphi)$, $J=J(\lambda_\varphi)$. There are finitely many pairs $(J,K)$ and countably many integer vectors $(n_k)$, hence for some $\varphi_1\ne\varphi_2$ these data coincide. As in 2.1(H) this gives (a) and (b) for the rows $K$ and the columns $J$. $\bullet$
\end{proof}

\begin{stmt}{(2) Proposition.}
$F\in ATM(\Omega)$ if and only if every maximizer $\lambda$ satisfies $c_k\lambda^{\alpha_k}\ne0$ for all $k$.
\end{stmt}
\begin{proof}
If $\|F_\sigma\|_{W(\Omega)}=\|F\|_{W(\Omega)}$ for some $\sigma\ne\sigma(F)$, a point $\lambda$ with $\sum_{\alpha_k\in\sigma}|c_k\lambda^{\alpha_k}|=\|F_\sigma\|$ is a maximizer of $\Phi$ and the terms outside $\sigma$ vanish at $\lambda$. Conversely, if a maximizer $\lambda$ kills some terms, then with $\sigma=\{\alpha_k:c_k\lambda^{\alpha_k}\ne0\}$ we get $\|F\|=\Phi(\lambda)\le\|F_\sigma\|\le\|F\|$. $\bullet$
\end{proof}
Together with (1), (2) gives Theorem 2.1(K) at once.

\begin{stmt}{(3) Proposition (regular domains).}
Call $\Omega$ \emph{regular} if every point $\zeta\in\overline\Omega$ is dominated, $|\zeta_j|\le|\zeta'_j|$ for all $j$, by a point $\zeta'\in\overline\Omega$ with all coordinates $\zeta'_j\ne0$. If $\Omega$ is regular then every polynomial $F$ with $F(0)=0$ is in $ATM(\Omega)$, and so \emph{a polynomial is free in $\Omega$ if and only if it satisfies (a)--(b) of 2.1(H)}.
\end{stmt}
\begin{proof}
If a maximizer $\lambda$ has $\lambda_j=0$ for a variable $j$ occurring in $F$, take $\zeta'\ge|\lambda|$ with all coordinates nonzero; the terms of $F$ do not decrease, and a term containing $\zeta_j$ (zero at $\lambda$) becomes positive; so $\Phi(\zeta')>\Phi(\lambda)=R_F$, a contradiction. Apply (2) and Theorem 2.1(K). $\bullet$
\end{proof}
Regular are polydiscs $r_1\D\times\dots\times r_N\D$ with arbitrary radii and, for instance, $\D^N\cap\rho\,\B^N_p$ with $\rho>1$. The $\ell^p$-balls $\B^N_p$, $p<\infty$, $N\ge2$, are not regular: the point $(1,0,\dots,0)$ is dominated only by itself.

(4) The nonregularity of balls is not a technical issue: \emph{if a bounded complete Reinhardt domain $\Omega\subset\C^2$ is contained in a ball $\B^2_q$, $q<\infty$, and contains the unit discs $\D\times\{0\}$ and $\{0\}\times\D$, then the polynomial $F=\zeta_1^n+\zeta_2^n+\zeta_1^n\zeta_2^n$, $n\ge2q$ an integer, is free in $\Omega$ but not in $\D^2$.} Indeed, with $a=|\zeta_1|^q$, $b=|\zeta_2|^q$, $a+b<1$, $s=n/q\ge2$ we have $|F|\le a^s+b^s+(ab)^s\le a^2+b^2+a^2b^2\le(a+b)^2<1$ on $\Omega$, $F(\zeta_1,0)=\zeta_1^n$ fills $\D$ so $F(\Omega)=\D$, while $\1\notin A\R^2$ for the rows $(n,0),(0,n),(n,n)$.

\pt{2.1(Q) Free polynomials in the polydisc: phases and hyperplanes.} Here we reformulate 2.1(H) in a form in which the roles of the Fourier spectrum and of the arguments of the coefficients are separated. As in 2.1(H), $F=\sum_{k=1}^mc_k\zeta^{\alpha_k}$, $F(0)=0$, $c_k=|c_k|e^{i\theta_k}$, $A=(\alpha_{k,j})$.

\begin{stmt}{(1) Theorem.}
The following are equivalent: (i) $F$ is free in $\D^N$; (ii) conditions (a)--(b) of 2.1(H); (iii) there are $\vartheta\in\R^N$, $\varphi\in\R$ and $u\in\R^N$ such that
\[
\theta_k+\langle\alpha_k,\vartheta\rangle\equiv\varphi\pmod{2\pi},\quad k=1,\dots,m\qquad\text{(phase condition)},
\]
\[
\langle\alpha_k,u\rangle=1,\quad k=1,\dots,m\qquad\text{(hyperplane condition)}.
\]
\end{stmt}
\begin{proof}
(i)$\Leftrightarrow$(ii) is 2.1(H). (ii)$\Rightarrow$(iii): $\1=Au$ for some $u$, and $\theta=-A\vartheta+2\pi n$ for some $\vartheta$ and $n\in\Z^m$; take $\varphi=0$. (iii)$\Rightarrow$(ii): $\varphi\1=A(\varphi u)\in A\R^N$ and $\theta=\varphi\1-A\vartheta+2\pi n\in A\R^N+2\pi\Z^m$. $\bullet$
\end{proof}

(2) \emph{Remark (two roles; explicit filling of the disc).} The hyperplane condition says that all exponents lie in one affine hyperplane $\{x:\langle x,u\rangle=1\}$ ($u$ need not be positive). Under (iii), for $v\in(0,\infty)^N$, $s>0$, $t\in\R$ put $z_j(s,t)=e^{-sv_j}e^{i(\vartheta_j+tu_j)}\in\D$; then $F(z(s,t))=e^{i(\varphi+t)}R(s)$ with $R(s)=\sum_k|c_k|e^{-s\langle\alpha_k,v\rangle}$ continuous strictly decreasing from $\|F\|_W$ to $0$. So $v$ controls the moduli and $u$ the common rotation of all the monomials.

\begin{stmt}{(3) Proposition (testing the phase condition).}
The phase condition is equivalent to: $\sum_{k=1}^mq_k\theta_k\equiv0\pmod{2\pi}$ for every $q\in\Z^m$ with $A^Tq=0$ and $\sum_kq_k=0$.
\end{stmt}
\begin{proof}
The phase condition says $\theta\in V+2\pi\Z^m$ where $V$ is the column space of $[A,-\1]$, a subspace spanned by integer vectors. For such $V$ the subgroup $V+2\pi\Z^m$ of $\R^m$ is closed, hence it is the common kernel of the characters $x\mapsto e^{i\langle y,x\rangle}$ trivial on it; those are given by $y\in\Z^m\cap V^\perp=\{q\in\Z^m:A^Tq=0,\ \sum q_k=0\}$. $\bullet$
\end{proof}

(4) \emph{Corollary (homogeneous polynomials).} Let $F$ be homogeneous of degree $d$ and satisfy the phase condition. Then $F$ is free (in $\D^N$, and in every $\Omega$ by the Remark in 2.1(H)); indeed $u=(1/d,\dots,1/d)$ satisfies the hyperplane condition. If $c_k>0$, the phase condition holds with $\vartheta=0$, $\varphi=0$, and $F(\D^N)=(\sum_kc_k)\D$.

(5) \emph{Corollary (products and sums).} If $F,G$ are homogeneous polynomials with positive coefficients, then $FG$ is free and $\|FG\|_W=\|F\|_W\|G\|_W$; if $\deg F=\deg G$ then $F+G$ is free and $\|F+G\|_W=\|F\|_W+\|G\|_W$ (apply (4)).

(6) \emph{Corollary (positive coefficients).} A polynomial with positive coefficients is free if and only if $\sigma(F)$ lies in an affine hyperplane $\{x:\langle x,u\rangle=1\}$, $u\in\R^N$.

(7) \emph{Corollary (cyclic polynomials).} Let $H_1,\dots,H_n$ be homogeneous polynomials satisfying the phase condition (for instance with positive coefficients) and $a_1,\dots,a_n\in\C$, $|a_j|\ge\|H_j\|_W$. Then $F=\prod_j(a_j+H_j)$ has no zeros in $\D^N$ and is cyclic in every space $BX$ of Theorem 2.2(C) (see 2.2 below). For example, $F=1+\frac14(\zeta_1+\zeta_2)^2$ is cyclic in $H^2(\D^2)$ ($\|(\zeta_1+\zeta_2)^2\|_W=4$).

(8) Note that exponent vectors of a free polynomial need not be linearly independent (for example, $(\zeta_1+\dots+\zeta_N)^d$ has $\binom{N+d-1}{d}$ terms), in contrast with free Fourier spectra (Theorem 2.1(N)), where every polynomial with the spectrum in $\sigma$ must be free.

\bigskip
\pt{2.2. Cyclicity of free functions.} The principal result of the subsection is Theorem 2.2(C).

In what follows $\Omega$ is a domain as in 2.1(A) and the cyclicity in $W_0(\Omega)$ is understood in the sense of the topology $\sigma_*$ of 1.3 (bounded pointwise convergence on the open domain $\Omega$): for $F\in W_0(\Omega)$ let $E^\sigma_F$ be the smallest linear subspace of $W_0(\Omega)$ which contains $F$, is invariant under the multiplication by polynomials, and is $\sigma_*$-sequentially closed (if $f_n\in E^\sigma_F$, $\sup_n\|f_n\|_W<\infty$, $f_n\to f\in W_0(\Omega)$ pointwise on $\Omega$, then $f\in E^\sigma_F$). $F$ is called \emph{$\sigma_*$-cyclic} in $W_0(\Omega)$ if $E^\sigma_F=W_0(\Omega)$. Obviously, if $F(\zeta_0)=0$ for some $\zeta_0\in\Omega$, then $F$ is not $\sigma_*$-cyclic ($\{f:f(\zeta_0)=0\}$ is a polynomially invariant $\sigma_*$-closed subspace not containing $1$).

\begin{stmt}{2.2(A) Lemma.}
Let $A$ be a (commutative, unital) Banach algebra with $\|e\|_A=1$, $A_0$ -- a norm dense subalgebra of $A$, and $\Omega$ a set of characters of $A$ (for example, the evaluations at the points of a domain). Suppose $F=p+g\in A$ where $p$ is invertible, $\|p^{-1}\|_A\|g\|_A\le1$, and $\chi(F)\ne0$ for all $\chi\in\Omega$. Then the element $F$ is $\sigma_*$-weakly $A_0$-cyclic in $A$, in the following sense: there are $a_n\in A_0$ with $\sup_n\|a_nF\|<\infty$ and $\chi(a_nF)\to1$ for every $\chi\in\Omega$ (that is, the unit $e$ belongs to the $\sigma_*$-closure of $F\cdot A_0=\{aF:a\in A_0\}$ for the bounded pointwise convergence on $\Omega$).
\end{stmt}
\begin{proof}
It suffices to show that the unit $e$ belongs to the $\sigma_*$-closure of $F\cdot A_0$ (since then, $A_0\subset\clos_{\sigma_*}(F\cdot A_0)$, and $A_0$ is norm dense in $A$). Now, writing $F=p(e+p^{-1}g)$ and
\[
F_r=p(e+rp^{-1}g),\quad0<r<1,
\]
observe that $\|rp^{-1}g\|\le r<1$ and so $F_r$ is invertible for every $r$. Moreover,
\[
\|F_r^{-1}\|_A=\Big\|p^{-1}\sum_{n\ge0}(-rp^{-1}g)^n\Big\|_A\le\|p^{-1}\|_A\frac1{1-r}.
\]
Consequently, for every $r$, $0<r<1$,
\[
\|FF_r^{-1}\|_A=\|e+(F-F_r)F_r^{-1}\|_A\le1+\|F-F_r\|_A\|F_r^{-1}\|_A\le1+\|g-rg\|_A\|p^{-1}\|_A\frac1{1-r}=1+\|g\|_A\|p^{-1}\|_A .
\]
Also, approximating in norm the inverse $F_r^{-1}$ by elements in $A_0$, we find $a_n\in A_0$ with $\sup_n\|a_nF\|<\infty$ and $\|a_nF-FF_{r_n}^{-1}\|\to0$, $r_n\to1$. Since $\chi(F_r)=\chi(F)-(1-r)\chi(g)\to\chi(F)\ne0$, we have $\lim_{r\to1}\frac{\chi(F)}{\chi(F_r)}=1$ for every $\chi\in\Omega$, so that $\chi(a_nF)\to1$, and so $e\in\clos_{\sigma_*}(F\cdot A_0)$. The claim follows. 
\end{proof}

\textbf{Remark.} If $\|p^{-1}\|_A\|g\|_A<1$, the element $F$ is invertible and $F\cdot A_0$ is norm dense in $A$. The condition $\chi(F)\ne0$ cannot be dropped when $\|p^{-1}\|\|g\|=1$: $F=1-z$ in the Wiener algebra of the disc vanishes at $z=1\in\overline\D$.

\begin{stmt}{2.2(B) Proposition.}
If $F\in W_0(\Omega)$, $F\ne0$, $|\wh F(0)|\ge\|F-\wh F(0)\|_{W(\Omega)}$ and $F(\zeta)\ne0$ for every $\zeta\in\Omega$, then $F$ is $\sigma_*$-cyclic in $W_0(\Omega)$. Consequently, $F$ is norm cyclic in any reflexive ISL $BX$ such that $\Omega\subset\D^\infty_{X'}$ and $\|G\|_{BX}\le C\|G\|_{W(\Omega)}$ for $G\in W_0(\Omega)$.

For $\Omega=\D^N,\D^\infty$, the conditions mean $|\wh F(0)|\ge\sum_{0\ne\alpha\ge0}|\wh F(\alpha)|$ and $W(\D^N)\subset BX$.

If $|\wh F(0)|>\|F-\wh F(0)\|_{W(\Omega)}$ then $F$ is invertible in $W_0(\Omega)$; $F\in W_0(\Omega)$ is norm cyclic in $W_0(\Omega)$ if and only if it does not vanish in $\overline\Omega$.
\end{stmt}
\begin{proof}
Everything on $W_0(\Omega)$ follows from Lemma 2.2(A) with $A=W_0(\Omega)$, $A_0=\Pp$ and $\Omega$ the evaluations: $1$ is a $\sigma_*$-limit of $a_nF$, $a_n\in\Pp$, so $1\in E^\sigma_F$, hence $\Pp\subset E^\sigma_F$ and, since polynomials are norm dense, $E^\sigma_F=W_0(\Omega)$. The last claim follows from $\Delta(W_0(\Omega))=\overline\Omega$ (see 2.1(A)) and the Gelfand theory.

Let now $BX$ be as stated and $K=\clos_{BX}(F\cdot\Pp)$; $K$ is invariant under polynomials (the shifts are bounded) and weakly closed. The subspace $L=K\cap W_0(\Omega)$ is polynomially invariant, contains $F$, and is $\sigma_*$-sequentially closed: if $f_n\in L$, $\sup\|f_n\|_W<\infty$, $f_n\to f\in W_0(\Omega)$ pointwise, then $(f_n)$ is bounded in $BX$, so $f_n\to f$ weakly in $BX$ by 1.3, and $f\in K$. Hence $E^\sigma_F\subset L$; since $E^\sigma_F=W_0(\Omega)$, we get $\Pp\subset K$, and $K=BX$ because polynomials are dense in a reflexive ISL. $\bullet$
\end{proof}

\begin{stmt}{2.2(C) Theorem.}
Let $\Omega=\D^\infty_{X'}$ for an ISL $X$ (or any domain as in 2.1(A)) and
\[
F=\prod_{j=1}^mF_j
\]
a finite product of free functions $F_j\in W_0(\Omega)$ in $\Omega$ (nonzero constant factors are allowed). Then $F$ is $\sigma_*$-cyclic in $W_0(\Omega)$ if and only if $F(\zeta)\ne0$, $\zeta\in\Omega$.

If $X$ is reflexive and $W_0(\Omega)\subset BX$ (continuously), $F$ is also norm cyclic in $BX$. In particular, this is the case for $X=\ell^p(\Z_+(\infty),w_\alpha)$ with $1<p<\infty$, $0<\inf_\alpha w_\alpha\le\sup_\alpha w_\alpha<\infty$ (then $\D^\infty_{X'}\supset\D^\infty_{p'}$, and we take $\Omega=\D^\infty_{p'}$).
\end{stmt}
\begin{proof}
Suppose $F$ does not vanish in $\Omega$. Each nonconstant factor $F_j$ is free and does not vanish in $\Omega$, so $0\notin F_j(\Omega)=\wh F_j(0)+R_{F_j}\cdot\D$ and $|\wh F_j(0)|\ge R_{F_j}$. By Lemma 2.2(A), applied as in Proposition 2.2(B), for each $j$ there exist polynomials $p_{j,n}$ such that $\sup_n\|p_{j,n}F_j\|_W<\infty$ and $p_{j,n}(\zeta)F_j(\zeta)\to1$ for every $\zeta\in\Omega$ (for a constant factor take its reciprocal). Setting $p_n=\prod_{j=1}^m p_{j,n}$, we obtain
\[
\sup_n\|p_nF\|_W\le\prod_{j=1}^m\sup_n\|p_{j,n}F_j\|_W<\infty,\qquad p_n(\zeta)F(\zeta)\longrightarrow1\quad(\zeta\in\Omega).
\]
Thus $1\in E^\sigma_F$, which gives the $\sigma_*$-cyclicity of $F$. The necessity is obvious. The norm cyclicity in $BX$ follows as in Proposition 2.2(B) (for the stated $X$: $\|G\|_{BX}\le\sup w\cdot\|G\|_{\ell^1}=\sup w\cdot\|G\|_W$). 
\end{proof}

\pt{2.2(D) Comments.} Here we consider the case $\Omega=\D^N$ only.

(1) \emph{Using the products of free functions} gives much more examples of cyclicity than just a single free function. \emph{Indeed, the product of free polynomials need NOT be free:}

a) \emph{Example with $\wh F(0)\ne0$:} $F=(1+z_1)(1+z_2)=1+z_1+z_2+z_1z_2$ on $\D^2$ is not free in $\D^2$ because $\|F-1\|_W=3$ but $-3\notin(F-1)(\overline\D^2)$ (if neither factor vanishes, each $1+z_j$ has strictly positive real part for $z_j\in\overline\D$, so their product cannot be negative real; if a factor vanishes, $F=0$). On the other hand, $1+z_1$, $1+z_2$ are free and have no zeros in $\D^2$, so $F$ is $\sigma_*$-cyclic in $W(\D^2)$ by Theorem 2.2(C).

b) \emph{Example with zero constant terms:} if $F(z_1,z_2)=(z_1+z_2)(z_1-2z_2)=z_1^2-z_1z_2-2z_2^2$ is free in $\D^2$, then there exist $|z_j|\le1$ such that $F(z_1,z_2)=4$ ($\|F\|_W=4$), and so we need to have $z_1^2=1$, $z_1z_2=-1$, $z_2^2=-1$ which is impossible.

On the other hand, as it is easy to see, the polynomials $z_1+z_2$, $z_1-2z_2$ are free. $\bullet$

(2) Comments 2.1(L), 2.1(O), 2.1(P) and 2.1(Q) contain more examples of free functions.

\bigskip
\begin{center}\textbf{3. Cyclicity via boundary smoothness in the Drury--Arveson spaces.}\end{center}

\pt{3.1. Introduction.} In this section, we consider spectrally related conditions sufficient for the cyclicity in the weighted Drury--Arveson spaces $BX=\DA^p_s$.

Recall that by the definition, a \emph{weighted Drury--Arveson space} (in finite or infinite variables) is the Fourier--Bohr transform $BX=B\ell^p(\Z_+(\infty),w_\alpha)$ (respectively, $B\ell^p(\Z_+^N,w_\alpha)$), denoted also $\DA^p_s$, $1\le p\le\infty$, $s\in\R$ where
\[
X=\ell^p(\Z_+(\infty),w_\alpha)=\Big\{x=(x_\alpha)_{\alpha\in\Z_+(\infty)}:\ (x_\alpha w_\alpha)\in\ell^p\Big\},\ \text{ and}
\]
\[
w_\alpha=\Big(\frac{\alpha!}{|\alpha|!}\Big)^{1/p'}\cdot(|\alpha|+1)^s,\quad\alpha\in\Z_+^N
\]
(in particular, $w_\alpha=(|\alpha|+1)^s$ for $p=1$).

The domain of the definition for $F\in\DA^p_s$ is $\D^N_{X'}=\B^N_{p'}$ or $\overline\B^N_{p'}$ (in finitely many variables: for $1<p\le\infty$, according to $sp'\le1$ or $sp'>1$; for $p=1$, according to $s<0$ or $s\ge0$), where
\[
\B^N_{p'}=\Big\{\zeta\in\C^N:\ \Big(\sum_{j=1}^N|\zeta_j|^{p'}\Big)^{1/p'}<1\Big\}
\]
stands for the open unit $p'$-ball in $\C^N$. See \cite{Nik2023}, Lemma 8.1. For $p=2$, we simplify $\B^N_2=\B^N$, and for $p=1$, $\B^N_{p'}=\D^N$ and $\DA^1_s$ is a weighted Wiener algebra of the polydisc. The original Drury--Arveson space corresponds to $p=2$, $s=0$, see \cite{HaSh2025}.

In the treatments of the ISL spaces, the case of the countably many variables is usually a direct copy of those of finitely many ones; this is why we often restrict ourselves only to the latter.

Below, we give 1) a short summary of known cyclicity results for the spaces $\DA^p_s$, then 2) consider the cyclicity of free functions in $\DA^p_s$ as well as the related properties of the Wiener algebra $W(\B^\infty_{p'})$, and finally 3) the cyclicity criteria originating from the smoothness phenomena in certain subspaces of $\DA^p_s$.

\pt{3.1(A) What is known on the cyclicity in $\DA^p_s$.} \emph{(1) The algebra cases $s>1/p'$.} The space $\DA^p_s$ is a function algebra (a Banach algebra after an equivalent renorming) for $s>1/p'$, (for $p>1$; and $s\ge0$ for $p=1$). (For $p=2$ and $s>1/2$, it was proved in \cite{OrF2006}, Theorem 4.1, and then -- with a very short proof -- in \cite{AHMcCR2022}, Lemma 14.2, in both cases, using the reproducing kernel techniques and certain integration expressions for the norm coming from the specific Hilbert space structure; for a general $p$ -- see \cite{Nik2023}).

\emph{In the Banach algebra cases, the maximal ideal space is $\overline\B^N_{p'}$, and so the criterion of the cyclicity of $F\in\DA^p_s$ is $F(\zeta)\ne0$, $\forall\zeta\in\overline\B^N_{p'}$.}

For $p<\infty$ this follows from polynomial density and the Gelfand theory. For $p=\infty$, $s>1$ and finite $N$, a short additional argument is needed. For $F=\sum_\alpha c_\alpha\zeta^\alpha$ set
\[
b_n(F)=\sup_{|\alpha|=n}|c_\alpha|\frac{\alpha!}{n!},\qquad M(F)=\sum_{n\ge0}b_n(F).
\]
The multinomial formula gives $b_n(FG)\le\sum_{j=0}^n b_j(F)b_{n-j}(G)$. Applying this to powers and using $(1+n_1+\cdots+n_m)^s\le m^s\max_j(1+n_j)^s$, we get
\[
\|F^m\|\le m^{s+1}\|F\|\,M(F)^{m-1}.
\]
Thus every character satisfies $|\chi(F)|\le M(F)$ by the spectral radius formula. Since $s>1$, the homogeneous degree truncations of $F$ converge in $M$ and are polynomials when $N<\infty$. Hence every character is determined by its values on the coordinate functions, and is an evaluation at a point of $\overline\B^N_1$ (apply $|\chi(F)|\le M(F)$ to linear forms to see that the vector of coordinate values has $\ell^1$-norm at most $1$). Finally, an invertible $F$ is weak-star cyclic because polynomials are weak-star dense and multiplication by $F$ is weak-star continuous (each coefficient of a product is a finite sum, so the adjoint preserves finitely supported sequences, and boundedness extends this to the predual); the converse follows from the continuity of evaluations in $\sigma(X,X')$.

Recall that, in general, the weighted space $B\ell^p(\Z^N_+,w_\alpha)$ is an algebra if the weight $w_\alpha$ satisfies
\[
\sup_{\gamma\ge0}\Big(\sum_{\alpha+\beta=\gamma}\Big(\frac{w_\gamma}{w_\alpha w_\beta}\Big)^{p'}\Big)^{1/p'}<\infty
\]
(and ``only if'' in case of a $\log$-concave weight); \emph{for $N=1$} see \cite{Nik1974}, \cite{ENZ1999} and for the multidimensional analogue \cite{Nik2023}.

(2) \emph{For $s\le1/p'$}, a generic function $F\in\DA^p_s$ is not defined outside of the open ball $\B^N_{p'}$, and the cyclicity property depends on its boundary behaviour. Below we list a few fundamental results.

(2a) \emph{The case $N=1$} is extensively studied. We briefly mention a few results related to this paper, often without formal statements and/or formal references.

-- For $N=1$ and $p=2$, $s=0$, the cyclicity criterion is classical: \emph{function $F\in H^2(\D)$ is cyclic if and only if it is ``Beurling outer''} (V.I.~Smirnov \cite{Smi1928}, \cite{Smi1932}; see any book on Hardy classes). Moreover, every (closed) invariant subspace $zE\subset E\subset H^2$ has the form $E=I\cdot H^2$ where $I$ stands for a ``Beurling inner function'' (A.~Beurling, 1945, \cite{Beu1949}).

-- For $N=1$ and $p=2$, $w_n=(1+n)^k$, $k=1,2,\dots$ (in which case $\DA^2_k=H^2_k=:\{F:F^{(k)}\in H^2(\D)\}$ is in fact an algebra), the complete description of $z$-invariant subspaces (closed ideals) is known due to B.~Korenblum (1972) \cite{Kor1972}: every ideal is defined by its divisor of inner zeros, the boundary sets of common zeros of consecutive derivatives of orders $d\le k$ (satisfying the Carleson finite entropy condition), and by a Beurling singular inner function.

-- For $N=1$ and many other combinations of $p$ and $(w_n)$, no complete description of invariant subspaces (ideals) is known; however, the following phenomena are observed (among others):

-- \emph{in the Wiener algebra $W=B\ell^1(\Z_+)$} ($p=1$, $w_n=1$), there exist nonfinitely generated ideals (A.~Atzmon, 1972) \cite{Atz1972};

-- \emph{in the classical $B\ell^p(\Z_+)$ spaces}, $p>2$, there exist invariant subspaces $E\subset B\ell^p(\Z_+)$ of an arbitrary index $\dim(E/zE)\ge1$ (E.~Abakumov and A.~Borichev, 2002) \cite{AbB2002};

-- for $N=1$, $p=2$, $s=-1/2$, \emph{the classical Bergman space $\DA^2_{-1/2}$} where the norm can be expressed as
\[
\|F\|^2=\frac1\pi\int_\D|F|^2\,dx\,dy,
\]
there exist non-cyclic functions $F\in\DA^2_{-1/2}$ such that $1/F\in\DA^2_{-1/2}$ (A.~Borichev and H.~Hedenmalm, 1997) \cite{BoH1997};

-- for $N=1$, $p=2$, $s=1/2$, \emph{the classical Dirichlet space $\DA^2_{1/2}$} where the norm can be expressed as
\[
\|F\|^2=\|F\|_{H^2}^2+\frac1\pi\int_\D|F'|^2\,dx\,dy,
\]
the following L.~Brown--A.~Shields conjecture (1984) \cite{BrS1984} asserted that $F\in\DA^2_{1/2}$ is cyclic if and only if it is outer (in the Hardy space sense) and the set $E=\{\xi\in\T:\lim_{r\nearrow1}F(r\xi)=0\}$ has the logarithmic (Wiener) capacity zero: $\mathrm{cap}(E)=0$. The necessity of the condition is proved in 1984; several striking results in the positive direction were found by O.~El-Fallah, K.~Kellay and T.~Ransford, 2006 and 2010 (replacing the condition $\mathrm{cap}(E)=0$ with a stronger Hausdorff-type condition), see \cite{EKMR2014}. In a recent preprint, B.~Chen, X.~Fang and F.~Guo \cite{CFG2026} report a counterexample to the sufficiency: an outer Dirichlet-space function with a radial zero set of logarithmic capacity zero which is not cyclic.

(2b) \emph{For the case $N>1$ and $s\le1/p'$}, a very few cyclicity results are known:

-- \emph{if $s=0$, $p=2$ (the unweighted Drury--Arveson space) and $F,G\in\DA^2_0$ and $FG\in\DA^2_0$, then ($FG$ cyclic) $\Leftrightarrow$ ($F$ and $G$ cyclic)}; also, if $|F(\zeta)|\ge|G(\zeta)|$ and $G$ is cyclic then $F$ is (whereas $H^\infty(\B^N)$ is not the multiplier algebra of $\DA^2_0$) (A.~Aleman, K.-M.~Perfekt, S.~Richter, C.~Sundberg, J.~Sunkes, 2024) \cite{APRSS2024};

-- for $N=2$, $p=2$ and $s\in\R$, it is proved that \emph{for a polynomial $F$ nonvanishing in $\B^2$: (i) if $s\le1/4$, $F$ is cyclic; (ii) if $1/4<s\le1/2$, $F$ is cyclic IFF $Z(F)\cap\partial\B^2$ is finite; iii) if $s>1/2$ (the algebra case), $F$ is cyclic IFF $Z(F)\cap\partial\B^2=\emptyset$;} (\cite{KoV2022}) (for the Hardy-type spaces, a similar result is obtained earlier in \cite{KKRS2019});

-- for $N=4$, the polynomial $F(\zeta)=1-16\zeta_1\zeta_2\zeta_3\zeta_4$ does not vanish in $\B^4_2$ but is not cyclic in $\DA^2_0$ (S.~Richter and C.~Sundberg, 2012) \cite{RiS2012}.

\pt{3.1(B) Free functions in $\DA^p_s$.} Theorem 2.2(C) shows that a free polynomial $F$ (or a function) nonvanishing on a domain $\Omega$ is cyclic in the Wiener algebra $W(\Omega)$. The freedom of $F$, as well as the algebra $W(\Omega)$, depend on $\Omega$. In particular, it is interesting to understand the relations between $W(\Omega)$ and other ISLs $X$ in $\Omega$.

In this section, we consider the cases $X=\DA^p_s$ (and hence $\Omega=\B^N_{p'}$) and certain subspaces of $\DA^p_s$ defined by their Fourier spectrum.

Observe first that the domains $\Omega=\B^\infty_{p'}$, $1<p\le\infty$ are much narrower than the polydiscs $\D^N$ used in section 2 for the weighted Hardy type spaces. Respectively, the norms $\|F\|_{W(\Omega)}$ are rather small to be an effective tool for the cyclicity conditions in $\DA^p_s$. For example, even for a \emph{linear polynomial (form)} $F=\sum_{j=1}^Nc_j\zeta_j$ and $p=2$, $\Omega=\B^N$ we have only
\[
\|F\|_{W(\Omega)}=\Big(\sum_{j=1}^N|c_j|^2\Big)^{1/2},
\]
whereas already for a quadratic form $F=\sum_{j=1}^Nc_j\zeta_j^2$ the norm reduces to
\[
\|F\|_{W(\Omega)}=\max_j|c_j|.
\]
The first of these cases is however useful for cyclicity in $\DA^2_0$ as shows the following proposition (whose proof is (of course) not based on the inclusion $W(\B^N_{p'})\subset\DA^p_s$ (which in general is wrong!) but on direct computations and the fact that the affine functions from $W=B\ell^1(\Z_+(\infty))$, $F=c_0+\sum_{j\ge1}c_j\zeta_j$, are multipliers of $\DA^p_s$).

\pt{3.1(C) Proposition (\cite{Nik2023}).} \emph{(1) Let $X=\DA^p_s$ be as above, and let $F\in X\cap W$, $W=B\ell^1(\Z_+(\infty))$ be a linearly factorable function in the sense that $F=\prod_{j\ge1}F_j$, $F_j$ being linear affine functions, and}
\[
0<\prod_{j\ge1}\|F_j\|_W<\infty .
\]
\emph{If either $1<p\le\infty$ and $s\le1/p'$, or $p=1$ and $s<0$, and if $F(\zeta)\ne0$ for all $\zeta\in\B^\infty_{p'}$, then $F$ is $\sigma(X,X')$-cyclic in $X$.}

\emph{(2) Let $X=\DA^p_s$ be as above, and either $1<p<\infty$ and $s>1/p'$, or $p=1$ and $s\ge0$. Then $X$ is a function algebra on its maximal ideal space $\D^\infty_{X'}=\overline\B^\infty_{p'}$, and so a function $F\in X$ is cyclic if and only if $F(\zeta)\ne0$, $\forall\zeta\in\overline\B^\infty_{p'}$. For $p=\infty$, the analogous assertion holds in finitely many variables by 3.1(A). In infinitely many variables the maximal ideal space can be larger: for $s>1$, a nonprincipal ultrafilter limit of the evaluations at the unit coordinate vectors $e_j$ defines a character. This character vanishes on each coordinate function, but takes the value $1$ on $F=\sum_{j\ge1}\zeta_j\in\DA^\infty_s$, so it is not a point evaluation. We do not assert the corresponding cyclicity criterion in this infinite-dimensional case here.}

\textbf{Remark (on the inclusion $W(\B^N)\subset\DA^2_0$).} It is wrong already for $N=4$. Let $g=-16\zeta_1\zeta_2\zeta_3\zeta_4$. By the inequality between the arithmetic and geometric means, $\sup_{\B^4}16|\zeta_1\zeta_2\zeta_3\zeta_4|=1$, so $\|g^n\|_{W(\B^4)}=1$ for all $n$. On the other hand $\|g^n\|^2_{\DA^2_0}=256^n(n!)^4/(4n)!\asymp n^{3/2}$ by the Stirling formula. Hence for $a_n=(n+1)^{-6/5}$ the series $\sum_na_ng^n$ converges in $W(\B^4)$, while $\sum_na_n^2\|g^n\|^2\asymp\sum_nn^{-9/10}=\infty$. In particular the hypothesis $W(\Omega)\subset BX$ in Proposition 2.2(B) cannot be dropped: the monomial $g$ is free in $\B^4$, so $F=1+g=1-16\zeta_1\zeta_2\zeta_3\zeta_4$ is free, has no zeros in $\B^4$, and is $\sigma_*$-cyclic in $W(\B^4)$ by Theorem 2.2(C), but it is not cyclic in $\DA^2_0$ by the result of Richter and Sundberg quoted in 3.1(A).

In order to obtain some further Beurling-type ($F(\zeta)\ne0$) sufficient condition for the cyclicity we are setting the spectrum restrictions on the functions considered.

\pt{3.2. Semigroup spectrum restrictions for the cyclicity.} In view of the observation from 3.1(B), we are looking for the cyclicity criteria of $F\in X$, $X=\DA^p_s$ in terms of their Fourier spectrum $\sigma(F)$. In particular, we show that for many $1$-generated semigroup $S\subset\Z_+^\infty$ the cyclicity of $F$ having $\sigma(F)\subset S$ reduces to a Beurling-type condition $F(\zeta)\ne0$ ($\zeta\in\D^N_{X'}$).

\pt{3.2(A) Algebras of polynomials defined by Fourier spectrum.} Let $A\subset\Z_+^N$ be a subset containing $0$, and $\Pp(A)$ be the algebra of polynomials in $\C^N$ generated by $\zeta^\alpha$, $\alpha\in A$. If $S$ is the union of all sums $A+A+\dots+A$, then
\[
\Pp(A)=\Pp(S)=\Lin(\zeta^\alpha:\ \alpha\in S)
\]
and $S$ is a semigroup in $\Z_+^N$ containing $0$. (From now on, \emph{we always suppose that a semigroup of $\Z_+^N$ or $\Z_+^\infty$ contains $0$}). Conversely, whatever is a semigroup $S\subset\Z_+^N$, $\Pp(S)$ is a unital subalgebra of $\Pp[\C^N]$. The following two lemmas will be useful in what follows; some partial cases of the second one are mentioned in \cite{Nik2012}, \cite{Nik2026}.

\begin{stmt}{3.2(B) Lemma.}
Let $S\subset\Z_+^N$ be a semigroup. The following are equivalent.

(1) There exists a subgroup $G\subset\Z^N$ such that $S=G_+:=G\cap\Z_+^N$.

(2) $\alpha\in S$, $\alpha+\beta\in S$ and $\beta\in\Z_+^N$ imply $\beta\in S$.

We refer to a semigroup satisfying (1)--(2) as a \emph{restricted subgroup}.
\end{stmt}
\begin{proof}
(1)$\Rightarrow$(2): if $\alpha\in G_+$, $\alpha+\beta\in G_+$ then $\beta\in G$ and so $\beta\in G\cap\Z_+^N=G_+$.

(2)$\Rightarrow$(1). Indeed, $G=:S-S$ is a subgroup of $\Z^N$ and $S\subset G_+=G\cap\Z_+^N$. Conversely, if $\beta\in G_+$, then $\beta=\gamma-\alpha$ with $\alpha,\gamma\in S$. It follows $\alpha+\beta=\gamma\in S$ and $\alpha\in S$, $\beta\ge0$ which gives $\beta\in S$. Hence, $S=G_+$. $\bullet$
\end{proof}

In order to make subalgebras $\Pp(S)$ useful for the cyclicity problems we need the following fact.

\begin{stmt}{3.2(C) Lemma.}
Let $X$ be an ISL on $\Z_+^N$ and $G_+\subset\Z_+^N$ a restricted subgroup. Let further
\[
BX(G_+)=\clos_{BX}\Pp(G_+)
\]
be the subspace of $BX$ generated by monomials $\zeta^\alpha$, $\alpha\in G_+$, and $F\in BX(G_+)$. The following are equivalent.

(1) $F$ is cyclic in $BX$.

(2) $BX(G_+)=\clos_{BX}(F\cdot\Pp(G_+))$ (saying ``$F$ is cyclic in $BX(G_+)$'').
\end{stmt}
\begin{proof}
(2)$\Rightarrow$(1) because $1\in BX(G_+)$ and $1$ is cyclic in $BX$.

(1)$\Rightarrow$(2). Let $(q_i)$ be a net of polynomials such that $q_iF\to1$ in $\sigma(X,X')$. Denote $P_{G_+}$ the ``spectral'' projection on $BX(G_+)$:
\[
P_{G_+}\Big(\sum_{\alpha\ge0}c_\alpha\zeta^\alpha\Big)=\sum_{\alpha\in G_+}c_\alpha\zeta^\alpha .
\]
Since $X$ is a lattice, $P_{G_+}$ is contractive and $\sigma(X,X')$-continuous (the corresponding coordinate projection preserves $X'$). Its range is $BX(G_+)$, the $\sigma(X,X')$-closure of $\Pp(G_+)$, by truncation of the coefficients. Hence $P_{G_+}(q_iF)\to1$ in $\sigma(X,X')$. Moreover, $q_iF=P_{G_+}(q_i)F+(P_{G_+'}q_i)F$, where $G_+'=\Z_+^N\setminus G_+$, and the second summand has its spectrum in $G_+'$ because $\beta\in G_+'$ and $\alpha\in G_+$ imply $\alpha+\beta\in G_+'$ (by Lemma 3.2(B)). Thus $P_{G_+}(q_iF)=(P_{G_+}q_i)F$. Since polynomial multiplication is $\sigma(X,X')$-continuous (the shifts on $X$ induce their adjoints on $X'$), the $\sigma(X,X')$-closure of $F\cdot\Pp(G_+)$ contains every monomial with exponent in $G_+$, and so all of $BX(G_+)$. $\bullet$
\end{proof}

\pt{3.2(D) Comments. Examples.} (1) Let $m\in\N$, $m\ge2$ and $S=\{0\}\cup\{m+\Z_+\}$. Then $S$ is a semigroup, $S\subset\Z_+$, but \emph{not a restricted subgroup: $m\in S$ and $m+1\in S$ but $1\notin S$}.

(2) \emph{Monochrome spectrum.} Every $1$-generated semigroup $S=\{k\alpha:\ k\in\Z_+\}$, $\alpha\in\Z_+^N$ \emph{is a restricted subgroup} since $S=\Z_+^N\cap\{k\alpha:\ k\in\Z\}$.

(3) \emph{Polychrome spectra.} Let $\alpha_k\in\Z_+^N$, $k=1,\dots,m$ be a linearly independent family of multiindices, and $S=\sum_{k=1}^m\alpha_k\Z_+$ the corresponding $m$-generated semigroup in $\Z_+^N$. \emph{The following are equivalent:}

\hspace{1em}(3a) $S$ is a restricted subgroup.

\hspace{1em}(3b) $\supp(\alpha_k)\not\subset\bigcup_{s\ne k}\supp(\alpha_s)$ for every $k$, $1\le k\le m$.

In particular, pairwise disjoint $\alpha_k$ define a restricted subgroup $S$.

\emph{Indeed,} (3a)$\Rightarrow$(3b) because if (3b) is not true, there exists $k$ such that $\supp(\alpha_k)\subset\bigcup_{s\ne k}\supp(\alpha_s)$ and hence for sufficiently large integers $\lambda_s>0$, we have $\alpha_{k,j}\le\sum_{s\ne k}\lambda_s\alpha_{s,j}$ for every $j$. Now, letting $\alpha=\alpha_k$, $\beta=\sum_{s\ne k}\lambda_s\alpha_s-\alpha_k$ we obtain $\alpha,\alpha+\beta\in S$ and $\beta_j\ge0$ ($\forall j$), but $\beta\notin S$. Hence, $S$ is not a restricted subgroup (Lemma 3.2(B)), in contradiction with (3a).

Conversely, (3b)$\Rightarrow$(3a) since (3b) implies that $\forall k\ \exists j=j(k)$ such that $\alpha_{k,j}>0$ but $\alpha_{s,j}=0$, $\forall s\ne k$. It follows that if $\beta=\sum_{k=1}^m\lambda_k\alpha_k$ with $\lambda_k\in\Z$ and $\beta_j\ge0$, $\forall j$ then $\beta_{j(k)}=\lambda_k\alpha_{k,j(k)}$ and so, for every $k$, $\lambda_k\ge0$ which means $\beta\in S$. Then, (3a) follows. $\bullet$

\pt{3.3. Cyclicity in spectrally defined subspaces of $BX=\DA^p_s$.} Since the amount of free polynomials is rather limited to construct cyclic elements we consider yet another source for getting more cyclicity criteria.

Recall, that the weighted space $\DA^p_s$ in $\B^N_{p'}$ is a function algebra if and only if $s>1/p'$ for $1<p\le\infty$, or $s\ge0$ for $p=1$: the sufficiency is referred in point (1) of 3.1(A), and the necessity follows from $1$-variable subspace $\DA^p_s(G_+(\delta_1))=B\ell^p(\Z_+,(1+k)^s)$ (see notation in 3.3(B) below) where the criterion is classical.

In these algebra cases we have the cyclicity criterion $F(\zeta)\ne0$ for all $\zeta\in\overline\B^N_{p'}$. In this section we give similar criteria under the weaker conditions $s>\gamma$ where $\gamma<1/p'$ but for functions $F$ from certain subspaces defined in terms of the Fourier spectra of functions $F$.

\pt{3.3(A) Subspaces over the restricted subgroups.} Let $S\subset\Z_+^N$ be a semigroup and, as before,
\[
\DA^p_s(S)=:\Big\{F\in\DA^p_s:\ \sigma(F)\subset S\Big\}=\clos_{\sigma(X,X')}\Lin\Big(\zeta^\alpha:\ \alpha\in S\Big).
\]
As explained in 3.2(C) above, if $S$ is a restricted subgroup $G_+$ one can treat the cyclicity of functions $F\in\DA^p_s(G_+)$ always staying in the same subspace. Below, we prove the following claim.

\begin{stmt}{3.3(B) Theorem.}
Let $BX=\DA^p_s$, $\alpha\in\Z_+^N$, $\alpha\ne0$ and $G_+=G_+(\alpha)=:\alpha\Z_+$. Then,

(1) The norm $\|F\|_{BX}$, $F\in BX(G_+)$ is equivalent to
\[
\|F\|_\alpha=\Big(\sum_{k\ge0}\big|\wh F(k\alpha)\big|^pQ^{kp}(1+k)^{\gamma p}\Big)^{1/p},
\]
where
\[
\gamma=:\frac{L-1}{2p'}+s,\quad L=\#\supp(\alpha),\quad\text{and}\quad Q=:\prod_j\Big(\frac{\alpha_j}{|\alpha|}\Big)^{\alpha_j/p'},
\]
(with the usual supremum norm interpretation for $p=\infty$, and counting $\big(\frac{\alpha_j}{|\alpha|}\big)^{\alpha_j/p'}=1$ for $\alpha_j=0$). In particular, $Q=(\frac1L)^{L/p'}$ in case where $\alpha_j=0$ or $1$.

(2) $\DA^p_s(G_+(\alpha))$ is a function algebra (a Banach algebra after equivalent renorming) if and only if
\[
\gamma=:\frac{L-1}{2p'}+s>1/p'\quad(\text{for }1<p\le\infty),
\]
or $s\ge0$ for $p=1$ (the weighted $\D^N$-Wiener algebra case).

The characters of the algebra are the evaluations at the points of $\overline\B^N_{p'}$ (two points define the same character iff they have the same $\zeta^\alpha$, so the maximal ideal space is the closed disc $\{|\zeta^\alpha|\le Q\}$ via $\zeta\mapsto\zeta^\alpha$), and in particular $\DA^p_s(G_+(\alpha))\subset C(\overline\B^N_{p'})$.
\end{stmt}

Before proving the theorem we comment it and derive some corollaries.

\pt{3.3(C) Comments and corollaries.}

(1) \emph{Corollary.} Under the conditions of (2) of 3.3(B), \emph{a function $F\in\DA^p_s(G_+(\alpha))$ is cyclic in $\DA^p_s$ if and only if $F(\zeta)\ne0$, $\forall\zeta\in\overline\B^N_{p'}$.}

Indeed, the result follows directly from 3.3(B) and 3.2(C): $F$ is cyclic in $\DA^p_s$ iff it is cyclic in the algebra $\DA^p_s(G_+(\alpha))$, iff it does not vanish at the characters. Indeed, nonvanishing implies invertibility in the algebra, hence cyclicity (in the weak-star sense when $p=\infty$, by weak-star density of polynomials and weak-star continuity of multiplication); conversely, a zero at an evaluation character prevents cyclicity. $\bullet$

(1') \emph{Corollary (the nonalgebra case).} If $1<p<\infty$, $\gamma\le1/p'$ and $F=f(\zeta^\alpha)$ with a polynomial $f$, then $F$ is cyclic in $\DA^p_s$ if and only if $F(\zeta)\ne0$ for all $\zeta\in\B^N_{p'}$ (the \emph{open} ball). Indeed, by 3.2(C) and 3.3(B)(1) the cyclicity of $F$ is equivalent to the cyclicity of the polynomial $f(Qu)$ in the one-variable space $B\ell^p(\Z_+,(1+k)^\gamma)$ whose domain is $\D$ when $\gamma\le1/p'$: the evaluation at a point $\lambda$, $|\lambda|\ge1$, is unbounded on polynomials, so its kernel $(u-\lambda)\Pp$ is dense and $u-\lambda$ is cyclic; for a polynomial without zeros in $\D$ the product of such factors is cyclic (cf.\ \cite{Nik2023}, 6.10(2)); a zero in $\D$ obviously prevents the cyclicity. $\bullet$

(2) \textbf{Hyperboloid $H$.} For the case $L=N$ and under the hypothesis of (2) Theorem 3.3(B), the functional
\[
F\longmapsto F(\zeta)\quad(\forall\zeta\in H),\ \text{is continuous on }\DA^p_s(G_+(\alpha))
\]
where $H=H_\alpha$ stands for a \emph{hyperboloid}
\[
H=\{\zeta\in\C^N:\ |\zeta^\alpha|\le Q\}\qquad(\text{for }\alpha=(1,\dots,1):\ \textstyle\prod_{j=1}^N|\zeta_j|\le(1/N)^{N/p'})
\]
containing $\B^N_{p'}$ and tangent to $\partial\B^N_{p'}$ at points $\zeta\in\partial\B^N_{p'}$ having $|\zeta_j|^{p'}=\alpha_j/|\alpha|$ for all $j$ (for $\alpha=(1,\dots,1)$, $|\zeta_1|=\dots=|\zeta_N|$). Unfortunately, it does not imply new (non)cyclicity conditions since $F(\zeta)$ takes the same values on the surfaces $\zeta^\alpha=\lambda$, $|\lambda|\le Q$, which intersect $\overline\B^N_{p'}$.

(3) \textbf{Beurling subspaces of $\DA^2_0$.} For $\alpha=\delta_j$ ($1\le j\le N$), the space $\DA^2_0(G_+(\alpha))$ is the classical Hardy space $H^2(\D)$, and so the cyclicity criterion for $\DA^2_0(G_+(\alpha))$ is given by the Smirnov theorem, and invariant subspaces in $\DA^2_0(G_+(\alpha))$ by the Beurling theorem (see 3.1(A)).

(4) \textbf{Dirichlet subspaces of $\DA^2_s$.} We keep the notation of Theorem 3.3(B). For $\gamma=:\frac{L-1}4+s=1/2$ the space $\DA^2_s(G_+(\alpha))$ is isomorphic to the classical Dirichlet space $\DA^2_{1/2}$ on the disc $\D$ (see 3.1(A) point (2a)) under the mapping
\[
J:\DA^2_s(G_+(\alpha))\longrightarrow\DA^2_{1/2},\qquad J(F)=\sum_{k\ge0}\wh F(k\alpha)Q^kz^k\quad(z\in\D).
\]
Moreover, $J$ transforms invariant subspaces of $\DA^2_s(G_+(\alpha))$ into $z$-invariant subspaces of $\DA^2_{1/2}$, and vice versa. It follows that $J(F)$ is cyclic in $\DA^2_{1/2}$ of the disc $\D$ if and only if $F$ is cyclic in $\DA^2_s$ of the ball $\B^N_2$.

Now, all results on cyclic functions of the Dirichlet space in $\D$ quoted in 3.1(A), in particular concerning the Brown--Shields conjecture, automatically apply to the cyclicity problem for functions $F\in\DA^2_s(G_+(\alpha))$ (which is equivalent to the cyclicity in the whole $\DA^2_s$).

For example, for $N\ge3$ and $L=3$ we get $s=0$, and so that the cyclicity in these subspaces $\DA^2_0(G_+(\alpha))$ of the flat Drury--Arveson space $\DA^2_s$ of $\B^N_2$ directly depends on the one-variable capacity conditions on the boundary zero set of $J(F)$. (In particular, for $N=L=3$ the polynomial $1-3^{3/2}\zeta_1\zeta_2\zeta_3$ is cyclic in $\DA^2_0(\B^3)$, while for $N=L=4$ the polynomial $1-16\zeta_1\zeta_2\zeta_3\zeta_4$ is not: for $L=4$, $\gamma=3/4>1/2$ and we are in the algebra case, with a zero on $\overline\B^4$.)

(5) \textbf{Bergman subspaces of $\DA^2_s$.} Similarly to the previous comment but for $\gamma=:\frac{L-1}4+s=-1/2$, we obtain an isomorphic transfer of the cyclicity properties in the Bergman space $\DA^2_{-1/2}$ of the disc $\D$ to the corresponding subspace of $\DA^2_s$ on $\B^N_2$, $N\ge L$. In particular (see Comments (2a) in 3.1(A)), for these values of $s$ and $L$, \emph{there exist a noncyclic $F\in\DA^2_s(G_+(\alpha))$} (and so noncyclic in $\DA^2_s$ of $\B^N_2$) \emph{such that $1/F\in\DA^2_s$}.

For example, for $N=L=1$ it concerns (of course!) $s=-1/2$, for $N=L=2$ -- $s=-3/4$, and for $N=L=3$ -- $s=-1$.

(6) \textbf{Korenblum subspaces of $\DA^2_s$.} Similarly to (3)--(4), for $\gamma=:\frac{L-1}4+s=k$, $k\in\N$ we obtain subspaces of $\DA^2_s$ (over $\B^N_2$, $N\ge L$) isomorphic to the Korenblum spaces $H^2_k$, and so we transfer to $\DA^2_s$ all refined information on the invariant subspaces. For example, for $L=1$ -- $s=k$ (of course\dots), for $L=2$ -- $s=k-1/4$, etc.

In order to get a Korenblum subspace (subalgebra) in the unweighted Drury--Arveson space $\DA^2_0$, we need $L=4k+1$, $k\ge1$ (having $L\le N$).

(7) \textbf{Polychrome spectra.} In a sense, the case of a restricted subgroup $G_+$ with several generators, $G_+=\sum_{1\le k\le m}\alpha_k\Z_+$, as it is defined in 3.2(D), can be also (partially) treated similarly to that considered in Theorem 3.3(B). For example, for $1<p\le\infty$ the following analog of the condition from Theorem 3.3(B) is still necessary in order the subspace $\DA^p_s(G_+)$ to be an algebra:
\[
\tilde\gamma=:\frac{\tilde L-1}{2p'}+s>\frac1{p'},\qquad\tilde L=\min_{1\le k\le m}\#\supp(\alpha_k).
\]
Indeed, $\DA^p_s(\alpha_k\Z_+)$ is a closed subalgebra of $\DA^p_s(G_+)$, for every $k$, hence an algebra, and Theorem 3.3(B)(2) gives $\gamma_k=\frac{\#\supp(\alpha_k)-1}{2p'}+s>1/p'$ for every $k$. For $p=1$, the corresponding necessary condition is $s\ge0$.

\pt{3.3(E) Proof of theorem 3.3(B).} (1) We simplify the notation $\|\cdot\|_{BX}=\|\cdot\|$, $BX=\DA^p_s$. By definition, for a function $F\in\DA^p_s(G_+(\alpha))$,
\[
\|F\|=\Big(\sum_{k\ge0}\big|\wh F(k\alpha)\big|^p\Big(\frac{(k\alpha)!}{(k|\alpha|)!}\Big)^{p/p'}(1+k|\alpha|)^{sp}\Big)^{1/p}.
\]
Applying the Stirling formula we get for $k\ge1$ (all products below in this computation are over $j\in\supp(\alpha)$)
\begin{align*}
\frac{(k\alpha)!}{(k|\alpha|)!}&=\frac{(k\alpha_1)!\cdots(k\alpha_N)!}{(k|\alpha|)!}=\frac{\prod\big((k\alpha_j/e)^{k\alpha_j}(2\pi k\alpha_j)^{1/2}\big)}{(k|\alpha|/e)^{k|\alpha|}(2\pi k|\alpha|)^{1/2}}\cdot(1+o(1))\\
&=\prod\big((\alpha_j/|\alpha|)^{k\alpha_j}\big)\cdot\frac{\prod(2\pi k\alpha_j)^{1/2}}{(2\pi k|\alpha|)^{1/2}}(1+o(1))=c\,q^k\,\frac{k^{L/2}}{k^{1/2}}(1+o(1))=c\,q^k\,k^{L/2-1/2}(1+o(1)),
\end{align*}
where $c>0$ is a constant (depending on $\alpha$), $L=\#\supp(\alpha)$ and
\[
q=\prod\Big(\frac{\alpha_j}{|\alpha|}\Big)^{\alpha_j},
\]
(where by agreement, $\big(\frac{\alpha_j}{|\alpha|}\big)^{\alpha_j}=1$ if $\alpha_j=0$). This gives the equivalence of the norm $\|F\|$ to
\[
\|F\|_\alpha=\Big(\sum_{k\ge0}\big|\wh F(k\alpha)\big|^pQ^{kp}(1+k)^{\gamma p}\Big)^{1/p},
\]
where $Q=q^{1/p'}=\prod\big(\frac{\alpha_j}{|\alpha|}\big)^{\alpha_j/p'}$ and $\gamma=\frac{L-1}{2p'}+s$, what is claimed in the theorem.

(2) Using (1), the space $\DA^p_s(G_+(\alpha))$ is isomorphic to the one-variable space $B\ell^p(\Z_+,Q^k(1+k)^\gamma)$ by $F\mapsto\sum_k\wh F(k\alpha)u^k$, under which the multiplication by $\zeta^\alpha$ is the multiplication by $u$; apply 3.1(A)(1) to this space (for the algebra criterion in one variable, see \cite{Nik1974}, \cite{ENZ1999}), the maximal ideal space being $\{|u|\le Q\}=\{\zeta^\alpha:\zeta\in\overline\B^N_{p'}\}$ since $\max_{\overline\B^N_{p'}}|\zeta^\alpha|=Q$ (weighted arithmetic--geometric means inequality). $\bullet$
 
 {\bf AI Statement.} AI tools were used solely for proofreading, including the correction of typographical, spelling, and grammatical errors. All mathematical results and proofs were developed by the authors, who take full responsibility for the content of the manuscript.

\bigskip

\nocite{Nik2018,RiS2016,Rom1951}

\bigskip
\noindent 	
	 Université Gustave Eiffel, LAMA, (UMR 8050), UPEM, UPEC, CNRS, 77454, Marne-la-Vallée, France; 
	 evgueni.abakoumov@univ-eiffel.fr

\medskip
\noindent Universit\'e de Bordeaux, Institut de Math\'ematiques, 351 cours de la Lib\'eration, Talence 33405, France; nikolski@math.u-bordeaux.fr

\end{document}